\documentclass[11pt,reqno,oneside]{amsproc}
\usepackage[T1]{fontenc}
\usepackage[margin=1in]{geometry}
\usepackage{amsmath,amsthm,amssymb}
\usepackage{times}
\usepackage[dvipsnames]{xcolor}
\usepackage[unicode,breaklinks=true,colorlinks=true,linkcolor=blue,urlcolor=blue,citecolor=blue]{hyperref}
\hypersetup{pdftitle={Inertial manifolds for higher-order equations on the circle and the Navier-Stokes equations on the sphere},
  pdfauthor={Benjamin Ingimarson, Igor Kukavica, Qi Xu},
  pdfkeywords={higher-order parabolic equation, Navier-Stokes equations, inertial manifold, Fourier modes, spherical harmonics, exponential tracking}}

\newtheorem{theorem}{Theorem}[section]
\newtheorem{lemma}[theorem]{Lemma}
\newtheorem{proposition}[theorem]{Proposition}
\newtheorem{corollary}[theorem]{Corollary}

\newcommand{\RR}{\mathbb{R}}
\newcommand{\TT}{\mathbb{T}}
\newcommand{\ZZ}{\mathbb{Z}}
\newcommand{\bbS}{\mathbb{S}}
\newcommand{\cA}{\mathcal{A}}
\newcommand{\cU}{\mathcal{U}}
\newcommand{\cG}{\mathcal{G}}
\newcommand{\cM}{\mathcal{M}}
\newcommand{\cF}{\mathcal{F}}
\newcommand{\cY}{\mathcal{Y}}
\newcommand{\cS}{\mathcal{S}}
\newcommand{\cD}{\mathcal{D}}
\newcommand{\p}{\partial}
\newcommand{\eps}{\epsilon}
\newcommand{\tm}{\theta_{-}}
\newcommand{\tp}{\theta_{+}}
\newcommand{\tR}{\widetilde{R}}
\newcommand{\norm}[1]{\lVert #1\rVert}
\newcommand{\andand}{\quad\text{and}\quad}
\DeclareMathOperator{\dist}{dist}
\DeclareMathOperator{\graph}{graph}
\DeclareMathOperator{\Lip}{Lip}
\DeclareMathOperator{\dv}{div}
\DeclareMathOperator{\curl}{curl}

\begin{document}

\title[Inertial manifolds on the circle and the sphere]{Inertial manifolds for higher-order equations on the circle\\ and the Navier--Stokes equations on the sphere}

\author{Benjamin Ingimarson}
\address{Department of Mathematics, University of Southern California, Los Angeles, CA 90089}
\email{ingimars@usc.edu}

\author{Igor Kukavica}
\address{Department of Mathematics, University of Southern California, Los Angeles, CA 90089}
\email{kukavica@usc.edu}

\author{Qi Xu}
\address{Department of Mathematics, University of Southern California, Los Angeles, CA 90089}
\email{xuqi@usc.edu}


\begin{abstract}
For every $n \geq 2$, we consider the equation $u_t + (-\p_x^2)^n u + f(u, \p_x u, \ldots, \p_x^{2n-1} u) = 0$ on $\mathbb{T}$, with $f$ smooth and an absorbing ball in $H^{2n}$, and the Navier--Stokes equations on the two-sphere with Hodge viscosity and a stationary $L^2$ body force.
For each of the two equations and for every sufficiently large $N$, we construct a positively invariant graph over the low modes, namely over the first $2N+1$ Fourier modes for the first equation and over the first $N$ degrees of vorticity harmonics for the second.
We show that this graph contains the global attractor and that, after a finite time, every solution is tracked by one solution on the graph, at a rate proportional to $N^{2n}$ in the $H^{2n - 1/4}$ norm for the first equation and at the rate $\nu (N+1)^2$ in the $H^1$ norm of the vorticity for the second.
In both cases, the graph is the part of a global inertial manifold for a single prepared flow that lies in an absorbing neighborhood.
\end{abstract}

\maketitle

\section*{Introduction}

An inertial manifold of a dissipative evolution equation is a finite-dimensional Lipschitz manifold in the phase space which is positively invariant under the dynamics and attracts all solutions at an exponential rate.
In particular, it contains the global attractor, and the dynamics on it are described by a finite system of ordinary differential equations.
Thus, although the equation is posed in an infinite-dimensional space, its long-time behavior is determined by finitely many degrees of freedom.
Inertial manifolds were introduced by Foias, Sell, and Temam in~\cite{FST}, where their existence was established under a spectral gap condition.
However, this condition fails for many equations of interest; most notably, the existence of an inertial manifold for the two-dimensional Navier--Stokes equations, in particular on the sphere, is a well-known open problem~\cite[Open Questions~16 and~17]{Rob13}.

Let $n \geq 2$ be an integer, and consider the equation
\begin{equation}\label{c-eq:main}
u_t + (-\p_x^2)^n u + f(u, \p_x u, \ldots, \p_x^{2n-1} u) = 0
\end{equation}
on the circle $\TT = \RR / 2\pi\ZZ$, where $f \colon \RR^{2n} \to \RR$ is a smooth function whose dependence on the derivatives up to order $2n-1$ is arbitrary.
We assume that \eqref{c-eq:main} has an absorbing ball in $H^{2n}$; see \eqref{c-eq:absorb} below for the precise statement.
We also consider the vorticity formulation of the Navier--Stokes equation
\begin{equation}\label{s-eq:ns}
\p_t \omega - \nu \Delta_{\bbS^2} \omega + B\omega \cdot \nabla \omega = F
\end{equation}
on the unit sphere $\bbS^2$, where $\nu > 0$ is the viscosity and $B$ denotes the Biot--Savart operator, i.e.,
\[
\dv B\omega = 0 \andand \curl B\omega = \omega .
\]
These two equations determine $B\omega$ uniquely since the sphere has no harmonic one-forms, and the operator $B$ gains one derivative.
Note that \eqref{s-eq:ns} is the curl of the velocity equation with Hodge viscosity, and the stationary vorticity force $F \in H^{-1}$ corresponds to a divergence-free body force $BF \in L^2$.

In this paper, we address the inertial manifold problem for the equations \eqref{c-eq:main} and \eqref{s-eq:ns}.
Namely, for each of them, we ask whether finitely many modes determine all the others along a family of solutions which tracks every orbit; here, the modes are the Fourier modes on the circle and the spherical harmonics on the sphere.
In Theorems~\ref{c-thm:main} and~\ref{s-thm:main} below, we obtain such a family for every sufficiently large cutoff~$N$, in the form of a positively invariant Lipschitz graph over the low modes which contains the global attractor and which, after a finite time, tracks every solution at an exponential rate.
The dimension of the graph is $2N+1$ for \eqref{c-eq:main} and $N(N+2)$ for \eqref{s-eq:ns}.

The difficulty in \eqref{c-eq:main} comes from the derivative of order $2n-1$ in the nonlinear term.
Indeed, a term of order $k$ costs $N^k$ on the $N$-th Fourier mode, while the gaps between the eigenvalues $\lambda_j = j^{2n}$ of $(-\p_x^2)^n$ are of order $N^{2n-1}$, so that $2n-1$ is the borderline order.
More precisely, we have
\[
\frac{\lambda_{N+1} - \lambda_N}{\lambda_{N+1}^{(2n-1)/2n} + \lambda_N^{(2n-1)/2n}}
= \frac{(N+1)^{2n} - N^{2n}}{(N+1)^{2n-1} + N^{2n-1}} \longrightarrow n .
\]
Hence, increasing $N$ does not compensate for a large coefficient of the top derivative, and the spectral gap condition of \cite{FST} is not satisfied.
The difficulty in \eqref{s-eq:ns} is of the same kind, this time coming from the derivative on the transported vorticity.
Indeed, the consecutive distinct eigenvalues $\lambda_j = j(j+1)$ of $-\Delta_{\bbS^2}$ satisfy
\[
\frac{\lambda_{N+1} - \lambda_N}{\sqrt{\lambda_{N+1}} + \sqrt{\lambda_N}} = \sqrt{\lambda_{N+1}} - \sqrt{\lambda_N} \longrightarrow 1 ,
\]
and thus, as above, increasing $N$ alone does not compensate for a large transport coefficient, and thus the spectral gap condition fails. 

We now briefly review earlier results related to ours.
In~\cite{K03}, a periodic change of variable was used to prove that the attractor of a scalar equation of even order is a Lipschitz graph over finitely many Fourier modes; see also~\cite{K05}.
For one-dimensional advection problems and for second-order equations, see \cite{KZ1, Kuk}.
For the two-dimensional Navier--Stokes equations on the torus, Kwak~\cite{Kwa} introduced a transformation which embeds the equations into a larger system whose nonlinearity does not lose derivatives, and a related enlarged system on the sphere was studied by Temam and Wang~\cite{TW}.
However, the proofs of the existence of an inertial manifold for the enlarged system given in \cite{Kwa, TW} are incorrect, as shown by Kostianko and Zelik in~\cite{KZ2}.
Namely, the linear part of the enlarged system is not self-adjoint and contains Jordan blocks, while the spectral gap condition applied in these works is valid only in the self-adjoint case, see \cite[Remark~4.3]{KZ2}.
Thus, the existence of an inertial manifold for the two-dimensional Navier--Stokes equations remained open.
We also mention the work of Vu and Nguyen~\cite{VN}, who consider Ebin--Marsden viscosity near a periodic solution.

The paper is organized as follows.
In Section~\ref{sec:results}, we state the two main theorems.
Theorem~\ref{c-thm:main} is proved in Part~\ref{part:circle}, which consists of Sections~\ref{c-sec:reduction}--\ref{c-sec:prepare}, while Theorem~\ref{s-thm:main} is proved in Part~\ref{part:sphere}, which consists of Sections~\ref{s-sec:reduction}--\ref{s-sec:prepare}.
The two proofs follow the same three steps, and we use the same notation for the corresponding objects.

In Section~\ref{c-sec:reduction}, we start by fixing an absorbing neighborhood $\cU$ of the global attractor $\cA$ of \eqref{c-eq:main}, see \eqref{c-eq:attr} and \eqref{c-eq:attraction}.
We then introduce the notion of a \emph{prepared flow}, which is a semiflow $S(t)$ that agrees with $S_0(t)$ on $\cU$, as in \eqref{c-eq:agree}, but may differ from it elsewhere.
With this notion at hand, we show that it suffices to construct a prepared flow which, for every sufficiently large $N$, has a global invariant graph $\cM_N$ over the low Fourier modes attracting all of its orbits exponentially.
The precise requirements are listed in \eqref{c-eq:agree}--\eqref{c-eq:trackS} of Proposition~\ref{c-prop:prepared}, and the part of $\cM_N$ in $\cU$ is then the graph of Theorem~\ref{c-thm:main}.

In Section~\ref{c-sec:graph}, we construct such a graph for the semilinear equation \eqref{c-eq:yeq} under the single condition \eqref{c-eq:cond} on its right-hand side $\cF$, see Lemma~\ref{c-lem:graph}, the proof of which follows the terminal-value argument of~\cite{Kuk}.
Note that the condition \eqref{c-eq:cond} permits a real multiple of $\p_x^{2n-1}$ of any size in the equation \eqref{c-eq:heq} for the difference of two solutions.
However, such a term does not affect the Dirichlet quotient of the difference, see~\cite{BT, CFNT}, and, in Lemma~\ref{c-lem:middle}, we show that the quotient of the weighted difference \eqref{c-eq:weight} cannot increase from the lower third to the upper third of a spectral gap.
Finally, in Proposition~\ref{c-prop:original}, we show that a change of variables $\Psi$ satisfying \eqref{c-eq:commute} and \eqref{c-eq:lowcoord} turns the graph for \eqref{c-eq:yeq} into the graph $\cM_N$ of a prepared flow.

In Section~\ref{c-sec:prepare}, we prepare \eqref{c-eq:main}, that is, we construct $\Psi$ and $\cF$ satisfying \eqref{c-eq:cond}, \eqref{c-eq:commute}, and \eqref{c-eq:lowcoord}.
The main point is that, in the new variable, the coefficient of the top derivative is constant in $x$ up to a small error, see \eqref{c-eq:prepared}, while the derivatives of order at most $2n-2$ cost less than the gap.

Sections~\ref{s-sec:reduction}--\ref{s-sec:prepare} then follow the same steps for \eqref{s-eq:ns}.
In Section~\ref{s-sec:reduction}, we reduce the proof of Theorem~\ref{s-thm:main} to the construction of a prepared flow with the properties stated in Proposition~\ref{s-prop:prepared}.

In Section~\ref{s-sec:graph}, we again use the terminal-value argument of~\cite{Kuk} to construct the graph for the semilinear equation \eqref{s-eq:yeq} under the single condition \eqref{s-eq:cond} on its right-hand side $\cF$, see Lemma~\ref{s-lem:graph}.
In this case, however, the difference of two solutions is controlled by the cone inequalities \eqref{s-eq:conediff} instead of a Dirichlet quotient.
Then, by Proposition~\ref{s-prop:original}, a change of variables $\Psi$ satisfying \eqref{s-eq:commute} and \eqref{s-eq:lowcoord} yields the graph $\cM_N$ of a prepared flow.

Finally, in Section~\ref{s-sec:prepare}, we prepare \eqref{s-eq:ns}, that is, we construct $\Psi$ and $\cF$ satisfying \eqref{s-eq:cond}, \eqref{s-eq:commute}, and \eqref{s-eq:lowcoord}.
Here, the main point is that, in the new variable, the large part $D_p$ of the transport acts skew-symmetrically within each harmonic degree, where it does not enter \eqref{s-eq:cond}, see \eqref{s-eq:Dp}.

\section{Main results}\label{sec:results}
In this section, we state the two main theorems.
Each of them provides a positively invariant graph over the low modes which contains the attractor and tracks all solutions.
In both cases, this graph is the intersection of a global inertial manifold for a prepared flow with an absorbing neighborhood of the attractor; the prepared flows are provided by Propositions~\ref{c-prop:prepared} and~\ref{s-prop:prepared}.
The two settings are different, and we introduce the notation for each of them separately.
The notation of Section~\ref{sec:res-circle} is used in Part~\ref{part:circle}, and the notation of Section~\ref{sec:res-sphere} is used in Part~\ref{part:sphere}.
In particular, the symbols $A$, $H^s$, $\norm{\cdot}_s$, $S_0(t)$, $\cA$, $P_N$, and $Q_N$ have different meanings in the two parts.
The same applies to the notation introduced in the proofs.

\subsection{Higher-order equations on the circle}\label{sec:res-circle}
We use real Sobolev spaces $H^s$ on $\TT$ and write
\[
A = (-\p_x^2)^n, \qquad H = H^0, \qquad \norm{u} = \norm{u}_{L^2}, \andand \norm{u}_s = \norm{(I + A)^{s/2n} u} .
\]
For a function $v$ on $\TT$, we abbreviate
\[
f[v] = f(v, \p_x v, \ldots, \p_x^{2n-1} v) .
\]
We denote by $S_0(t) u_0$ the solution of \eqref{c-eq:main} at time $t$ with $u(0) = u_0$.
We assume that every solution of \eqref{c-eq:main} with $u(0) \in H^{2n}$ exists for all $t \geq 0$, and that there is $R_0 > 0$ such that for every bounded $D \subset H^{2n}$,
\begin{equation}\label{c-eq:absorb}
\sup_{u \in D} \norm{S_0(t) u}_{2n} \leq R_0 
\end{equation}
for all sufficiently large $t$.

With the choice $\sigma = 2n - 1/4$, we have $H^\sigma \hookrightarrow C^{2n-1}$, and the ball in \eqref{c-eq:absorb} is compact in~$H^\sigma$.
Under the assumption \eqref{c-eq:absorb}, the equation \eqref{c-eq:main} generates a semiflow $S_0(t)$ on $H^\sigma$, and this semiflow has a global attractor~$\cA$; see Section~\ref{c-sec:attractor}.
We write $P_N$ for the projection onto the Fourier modes of frequencies $|j| \leq N$ and $Q_N = I - P_N$.
A graph over a subset of $P_N H$ consists of the points
\[
u = x + \varphi_N(x), \qquad x = P_N u, \andand Q_N u = \varphi_N(x) .
\]
Thus, only $x$ is free,
and on an open set of low coordinates the graph has dimension $2N + 1$.

\begin{theorem}\label{c-thm:main}
Let $n \geq 2$, and assume \eqref{c-eq:absorb}.
There is a constant $a \in (0,1]$ such that the following holds for every sufficiently large $N$.
There exist a bounded open set $O_N \subset P_N H$ and a Lipschitz map $\varphi_N \colon O_N \to Q_N H^\sigma$ such that the graph $\Gamma_N = \{ x + \varphi_N(x) : x \in O_N \}$ contains the attractor and is positively invariant, i.e.,
\begin{equation}\label{c-eq:inv}
\cA \subset \Gamma_N \andand S_0(t) \Gamma_N \subset \Gamma_N
\end{equation}
for all $t \geq 0$.
Moreover, for any solution $u$ of \eqref{c-eq:main} with $u(0) \in H^\sigma$, there exist $T \geq 0$ and a solution $u_*$ of \eqref{c-eq:main} on $[T, \infty)$ such that
\begin{equation}\label{c-eq:track}
u_*(t) \in \Gamma_N \andand \norm{u(t) - u_*(t)}_\sigma \leq C_{u,N} e^{-\beta_N (t - T)}
\end{equation}
for all $t \geq T$, where $\beta_N = \tfrac{1}{8} a^2 (N+1)^{2n}$.
\end{theorem}

We conclude this subsection with a remark on the reduced dynamics.
Since the graph $\Gamma_N$ is positively invariant by \eqref{c-eq:inv}, a solution on it is determined by its low modes $x = P_N u$, which satisfy the finite-dimensional equation
\[
\dot x + A x = - P_N f[u] , \qquad \text{where } u = x + \varphi_N(x) \andand x \in O_N .
\]
By \eqref{c-eq:track}, every solution of \eqref{c-eq:main} with initial value in $H^\sigma$ is tracked, after a finite time, by a solution of this system.

\subsection{The Navier--Stokes equations on the sphere}\label{sec:res-sphere}
We use real mean-zero Sobolev spaces $H^s$ on $\bbS^2$ and write
\[
A = -\Delta_{\bbS^2}, \qquad H = H^0, \qquad \norm{u} = \norm{u}_{L^2}, \andand \norm{u}_s = \norm{(I+A)^{s/2} u} .
\]
Denote by $S_0(t)\omega_0$ the solution of \eqref{s-eq:ns} at time $t$ with $\omega(0) = \omega_0$.
The equation \eqref{s-eq:ns} is well-posed in $H$, and the semiflow $S_0(t)$ has a global attractor $\cA$ in $H$; see Section~\ref{s-sec:attractor}.
We write $P_N$ for the projection onto harmonics of degrees $1$ through $N$ and $Q_N = I - P_N$.
As in Section~\ref{sec:res-circle}, a graph over a subset of $P_N H$ consists of the points $u = x + \varphi_N(x)$ with $x = P_N u$, and on an open set of low coordinates the graph has dimension $\sum_{j=1}^N (2j+1) = N(N+2)$.
Finally, we set $\theta_N = \nu (N+1)^2$.

\begin{theorem}\label{s-thm:main}
Let $\nu > 0$ and $F \in H^{-1}$.
For every sufficiently large $N$, there exist a bounded open set $O_N \subset P_N H$ and a Lipschitz map $\varphi_N \colon O_N \to Q_N H^1$ such that the graph $\Gamma_N = \{ x + \varphi_N(x) : x \in O_N \}$ contains the attractor and is positively invariant, i.e.,
\begin{equation}\label{s-eq:inv}
\cA \subset \Gamma_N \andand S_0(t) \Gamma_N \subset \Gamma_N
\end{equation}
for all $t \geq 0$.
Moreover, for any solution $\omega$ of \eqref{s-eq:ns} with $\omega(0) \in H$, there exist $T \geq 0$ and a solution $\omega_*$ of \eqref{s-eq:ns} on $[T, \infty)$ such that
\begin{equation}\label{s-eq:track}
\omega_*(t) \in \Gamma_N \andand \norm{\omega(t) - \omega_*(t)}_1 \leq C_{\omega,N} e^{-\theta_N (t-T)}
\end{equation}
for all $t \geq T$.
In addition, $\varphi_N \in C^{1,1/N}(O_N, Q_N H^1)$.
\end{theorem}

We conclude this subsection with two remarks on Theorem~\ref{s-thm:main}.
The first concerns the reduced dynamics.
Since the graph $\Gamma_N$ is positively invariant by \eqref{s-eq:inv}, a solution on it is determined by its low modes $x = P_N \omega$, which satisfy the finite-dimensional equation
\[
\dot x + \nu A x = P_N (F - B\omega \cdot \nabla \omega) , \qquad \text{where } \omega = x + \varphi_N(x) \andand x \in O_N .
\]
By \eqref{s-eq:track}, every solution of \eqref{s-eq:ns} is tracked, after a finite time, by a solution of this system.

The second remark concerns the velocity.
In velocity variables, the set $B \Gamma_N$ is a graph over $B O_N$ because $B$ preserves harmonic degrees and is invertible on the low modes.
Moreover, applying $B$ to \eqref{s-eq:track} yields the same rate in the $L^2$ norm of the velocity.
Finally, for an initial velocity in $L^2$, one may start at any positive time when the velocity belongs to $H^1$; see \cite[Theorem~2.1]{Ily}.

\part{Higher-order equations on the circle}\label{part:circle}
In this part, we prove Theorem~\ref{c-thm:main}.
We use the notation of Section~\ref{sec:res-circle} throughout.

\section{From an invariant graph to solutions of the equation}\label{c-sec:reduction}

\subsection{The attractor and its absorbing neighborhood}\label{c-sec:attractor}
We begin by fixing the set on which the equation will not be changed.
Recall that we assume \eqref{c-eq:absorb} and that $\sigma = 2n - 1/4$.
We claim that \eqref{c-eq:main} generates a semiflow $S_0(t)$ on $H^\sigma$ with a global attractor $\cA$, and that there is a bounded open neighborhood $\cU$ of $\cA$ in $H^\sigma$ with the following properties.
First,
\begin{equation}\label{c-eq:attr}
\cA \text{ is compact in } H^\sigma, \qquad S_0(t) \cA = \cA, \andand S_0(t) \cU \subset \cU
\end{equation}
for all $t \geq 0$.
Second, for every bounded $D \subset H^\sigma$,
\begin{equation}\label{c-eq:attraction}
\sup_{u \in D} \dist_{H^\sigma} (S_0(t) u, \cA) \longrightarrow 0 \andand S_0(t) D \subset \cU \quad \text{for all sufficiently large } t .
\end{equation}
Here, $\dist_X(u, E) = \inf_{v \in E} \norm{u - v}_X$.

The rest of this subsection contains the proof of this claim.
We first construct the semiflow and its attractor, which gives the first two properties in \eqref{c-eq:attr} and the convergence in \eqref{c-eq:attraction}, and then we construct~$\cU$.

Since $\sigma - (2n-1) = 3/4 > 1/2$, the space $H^{3/4}$ is an algebra, and $u \mapsto f[u]$ is Lipschitz from bounded subsets of $H^\sigma$ into~$H^{3/4}$.
With $H^{3/4}$ as the base space, \cite[Ch.~3]{Hen} gives local well-posedness and continuous dependence in $H^\sigma$.
For $t > 0$ the solutions are classical, and solutions from a bounded set in $H^\sigma$ are bounded in $H^{2n}$ after a short time.\footnote{\label{c-fn:smoothing}For $0 < t \leq 1$ and $r \geq 0$ the analytic semigroup estimate is $\norm{e^{-tA} v}_{s + r} \leq C t^{-r/2n} \norm{v}_s$.
On a bounded set in $H^\sigma$ the nonlinear term is bounded in $H^{3/4}$.
On the interval of local existence, Duhamel's formula therefore gives $\norm{u(t)}_{2n} \leq C t^{-1/8n} \norm{u(0)}_\sigma + C \int_0^t (t-s)^{-1 + 3/8n} \, ds$.
For a difference $w$ of two solutions the same formula gives $\norm{w(t)}_\sigma \leq \norm{w(0)}_\sigma + C \int_0^t (t-s)^{-\alpha} \norm{w(s)}_\sigma \, ds$ with $\alpha = (2n-1)/2n$.
See \cite[Chs.~1 and~3]{Hen} for the semigroup estimates.}
By \eqref{c-eq:absorb}, they are global and enter the ball of radius $R_0$ in $H^{2n}$.
Thus, $S_0(t)$ is a continuous semiflow on $H^\sigma$ with a compact absorbing set, and \cite[Ch.~I, Theorem~1.1]{Tem} gives the global attractor, the first two properties in \eqref{c-eq:attr}, and the attraction in~\eqref{c-eq:attraction}.

To construct $\cU$, we set
\begin{equation}\label{c-eq:U}
\cU = \Bigl\{ u \in H^\sigma : \ \sup_{t \geq 0} \dist_{H^\sigma} (S_0(t) u, \cA) < 1 \Bigr\}
\end{equation}
and verify the remaining properties.
First, the invariance of $\cA$ in \eqref{c-eq:attr} gives $\cA \subset \cU$.
Next, taking $t = 0$ in \eqref{c-eq:U}, we see that $\cU$ is bounded, while the semiflow property gives its positive invariance.
Moreover, by \eqref{c-eq:attraction}, the set $\cU$ absorbs every bounded subset of $H^\sigma$.
Finally, $\cU$ is open: Near any $u \in \cU$, the distance in \eqref{c-eq:U} is uniformly below $1/2$ for large times by the attraction in \eqref{c-eq:attraction}, while on the remaining compact time interval, we use the continuous dependence in~$H^\sigma$.
This completes the proof of \eqref{c-eq:attr} and \eqref{c-eq:attraction}.

\subsection{The prepared flow}\label{c-sec:seek}
By \eqref{c-eq:attraction}, every solution of \eqref{c-eq:main} with initial value in $H^\sigma$ enters the positively invariant set $\cU$ after a finite time, so its behavior for large times is not affected if the equation is changed outside~$\cU$.
We call a semiflow $S(t)$ on $H$ a \emph{prepared flow} if it agrees with $S_0(t)$ on $\cU$, as in \eqref{c-eq:agree} below.
Let $\beta_N = \tfrac{1}{8} a^2 (N+1)^{2n}$ be as in Theorem~\ref{c-thm:main}; the constant $a \in (0,1]$ is fixed in \eqref{c-eq:slope} and depends only on $n$, $f$ and~$\cU$.
The following proposition, which is proved in Sections~\ref{c-sec:graph} and~\ref{c-sec:prepare}, asserts that there is a prepared flow which is smoothing and which, for every sufficiently large $N$, has a global invariant graph over $P_N H$ that attracts every orbit at the rate~$\beta_N$.

\begin{proposition}[Prepared flow]\label{c-prop:prepared}
There is a semiflow $S(t)$ on $H$ such that
\begin{equation}\label{c-eq:agree}
S(t) u = S_0(t) u , \qquad u \in \cU , \quad t \geq 0 .
\end{equation}
It has the time-one smoothing property
\begin{equation}\label{c-eq:smooth}
\norm{S(1) u - S(1) v}_\sigma \leq C_D \norm{u - v} , \qquad u, v \in D ,
\end{equation}
on every bounded ball $D$ in $H$.
For every sufficiently large $N$, there is a Lipschitz map $\varphi_N \colon P_N H \to Q_N H$, Lipschitz into $H^\sigma$ on bounded sets, whose graph satisfies
\begin{equation}\label{c-eq:MN}
\cM_N = \graph \varphi_N \andand S(t) \cM_N = \cM_N
\end{equation}
for all $t \geq 0$.
Finally, for each $u \in H$ there exists $v \in \cM_N$ such that
\begin{equation}\label{c-eq:trackS}
\norm{S(t) u - S(t) v} \leq C_N e^{-\beta_N t} \dist_H (u, \cM_N) , \qquad t \geq 0 .
\end{equation}
\end{proposition}

\subsection{Returning to the original equation}\label{c-sec:return}
Properties \eqref{c-eq:MN} and \eqref{c-eq:trackS} make $\cM_N$ a global inertial manifold for~$S(t)$.
For $S_0(t)$, we use the part of this manifold in~$\cU$.
Namely, we prove Theorem~\ref{c-thm:main} with $\Gamma_N = \cM_N \cap \cU$ and with the constant $a$ from~\eqref{c-eq:slope}.

\begin{proof}[Proof of Theorem~\ref{c-thm:main} assuming Proposition~\ref{c-prop:prepared}]
Let $N$ be so large that Proposition~\ref{c-prop:prepared} provides the graph $\cM_N$.

\smallskip
\noindent\emph{Step~1.}
We first show that the attractor belongs to the graph, i.e., $\cA \subset \cM_N$.
Since $\cA \subset \cU$, the agreement \eqref{c-eq:agree} and the invariance in \eqref{c-eq:attr} give $S(t) \cA = S_0(t) \cA = \cA$ for $t \geq 0$.
Let $u \in \cA$, and let $v \in \cM_N$ be the point provided by \eqref{c-eq:trackS}.
Since $S(t) v \in \cM_N$ by \eqref{c-eq:MN}, we have
\[
\dist_H (S(t) u, \cM_N) \leq \norm{S(t) u - S(t) v} \leq C_N e^{-\beta_N t} \dist_H (u, \cM_N) .
\]
Taking the supremum over $u \in \cA$ and using $S(t) \cA = \cA$, we obtain
\begin{equation*}
\sup_{z \in \cA} \dist_H (z, \cM_N) = \sup_{u \in \cA} \dist_H (S(t) u, \cM_N) 
\leq C_N e^{-\beta_N t} \sup_{u \in \cA} \dist_H (u, \cM_N) .
\end{equation*}
The supremum is finite, since $\cA$ is bounded, and it does not depend on $t$.
Letting $t \to \infty$, we conclude that it is zero.
Thus, every point of $\cA$ has distance zero from $\cM_N$.
The graph $\cM_N$ is closed in~$H$, and therefore $\cA \subset \cM_N$.
Together with $\cA \subset \cU$, this proves the first assertion in \eqref{c-eq:inv}.

\smallskip
\noindent\emph{Step~2.}
Next, we show that $\cM_N \cap \cU$ is a graph of the asserted type and that it is positively invariant under~$S_0(t)$.
By the definition \eqref{c-eq:MN} of the graph,
\begin{equation}\label{c-eq:ON}
\cM_N \cap \cU = \graph (\varphi_N |_{O_N}) , \qquad \text{where } O_N = \{ x \in P_N H : x + \varphi_N(x) \in \cU \} .
\end{equation}
The set $O_N$ is open by continuity into $H^\sigma$ and bounded because $\cU$ is bounded.
Hence, $\varphi_N |_{O_N}$ is Lipschitz into~$H^\sigma$.
Thus, $\Gamma_N$ is the graph of the restriction of $\varphi_N$ to $O_N$, which is the map in Theorem~\ref{c-thm:main}.
For the invariance, let $u \in \cM_N \cap \cU$.
By \eqref{c-eq:agree}, \eqref{c-eq:MN}, and the positive invariance of $\cU$ in \eqref{c-eq:attr}, we have
\[
S_0(t) u = S(t) u \in \cM_N \andand S_0(t) u \in \cU ,
\]
which is the second assertion in \eqref{c-eq:inv}.

\smallskip
\noindent\emph{Step~3.}
Finally, we construct the tracking solution $u_*$.
The point $v$ supplied by \eqref{c-eq:trackS} may lie outside~$\cU$, so we must show that its orbit under $S(t)$ enters $\cU$, where $S(t)$ agrees with the original flow.
Let $u$ be a solution of \eqref{c-eq:main} with $u(0) \in H^\sigma$.
By \eqref{c-eq:attraction}, we may choose $T_0$ with $u_0 = u(T_0) \in \cU$.
Let $v \in \cM_N$ be the point provided by \eqref{c-eq:trackS} with $u_0$ in place of $u$.
By \eqref{c-eq:agree}, we have $S(t) u_0 = u(T_0 + t)$ for $t \geq 0$.
Both forward orbits are bounded in $H$ by \eqref{c-eq:trackS} and boundedness of~$\cU$, and thus they lie in a bounded ball $D$ of $H$.
For $t \geq 1$, the smoothing property \eqref{c-eq:smooth}, applied to the points $S(t-1) u_0$ and $S(t-1) v$ of $D$, and the tracking estimate \eqref{c-eq:trackS} give
\begin{equation}\label{c-eq:enter}
\norm{u(T_0 + t) - S(t) v}_\sigma \leq C_D \norm{S(t-1) u_0 - S(t-1) v} 
\leq C_D C_N e^{-\beta_N (t-1)} \dist_H (u_0, \cM_N) .
\end{equation}
Since $u(T_0 + t)$ approaches $\cA$ in $H^\sigma$ by \eqref{c-eq:attraction}, the estimate \eqref{c-eq:enter} shows that $S(t) v$ approaches $\cA$ in $H^\sigma$ as well.
The compact set $\cA$ lies in the open set $\cU$, so $S(s) v \in \cU$ for some $s \geq 1$.
With $T = T_0 + s$, we set
\[
u_*(t) = S_0(t - T) S(s) v = S(t - T_0) v, \qquad t \geq T .
\]
The equality follows from \eqref{c-eq:agree} at $S(s) v$.
Thus, $u_*$ is a solution of \eqref{c-eq:main} on $[T, \infty)$, and it lies in $\cM_N \cap \cU$ by~\eqref{c-eq:MN} and the positive invariance of $\cU$.
Applying \eqref{c-eq:enter} with $t$ replaced by $t - T_0$ and using $t - T_0 - 1 \geq t - T$, we obtain \eqref{c-eq:track}, and the proof is complete.
\end{proof}

We conclude this section with a remark on the role of the time-one smoothing property \eqref{c-eq:smooth} in the above proof.
The tracking estimate \eqref{c-eq:trackS} holds only in the norm of~$H$, while $\cU$ is a neighborhood of $\cA$ only in the topology of $H^\sigma$, and the tracking in \eqref{c-eq:track} is asserted in the norm of~$H^\sigma$.
In Step~3, the property \eqref{c-eq:smooth} turns \eqref{c-eq:trackS} into the estimate \eqref{c-eq:enter} in the norm of~$H^\sigma$, which shows both that the orbit of $v$ enters $\cU$, where it is a solution of \eqref{c-eq:main}, and that it tracks $u$ in $H^\sigma$ at the rate~$\beta_N$.

\section{Constructing the graph from a condition on the equation}\label{c-sec:graph}

\subsection{The condition on the nonlinearity}\label{c-sec:criterion}
The prepared flow of Proposition~\ref{c-prop:prepared} will be obtained from a semilinear equation for a new variable $y$, which is related to $u$ by a change of variables $u = \Psi(y)$.
In the new variable, the equation reads
\begin{equation}\label{c-eq:yeq}
y_t + A y = \cF(y), 
\end{equation}
where $\cF \colon H^{2n-1} \to H$ is bounded and globally Lipschitz. 
By \emph{preparing} the equation \eqref{c-eq:main} we mean constructing $\Psi$ and $\cF$ so that the solutions of \eqref{c-eq:main} in $\cU$ are the images under $\Psi$ of solutions of \eqref{c-eq:yeq}, and so that $\cF$ satisfies the condition \eqref{c-eq:cond} below.
The precise requirements are collected at the end of Section~\ref{c-sec:original}, and the construction is carried out in Section~\ref{c-sec:prepare}.
In the present section, we prove Proposition~\ref{c-prop:prepared} assuming that the equation has been prepared.
We construct the graph in the new coordinates first and return to the original low modes in Section~\ref{c-sec:original}.

Denote by $V(t)$ the semiflow of \eqref{c-eq:yeq}.
Standard parabolic theory gives a global semiflow on $H$ and
\begin{equation}\label{c-eq:Vsmooth}
\norm{V(1) y_1 - V(1) y_2}_\sigma \leq C \norm{y_1 - y_2}, \qquad y_1, y_2 \in H .
\end{equation}
Indeed, for $H^{2n-1}$ data, we use \cite[Ch.~3]{Hen}, now with the global Lipschitz constant of~$\cF$.
Throughout Part~\ref{part:circle}, $\alpha = (2n-1)/2n$.
For a difference $w$ of two solutions, the estimates in footnote~\ref{c-fn:smoothing} give $\norm{w(t)}_{2n-1} \leq C t^{-\alpha} \norm{w(0)} + C \int_0^t (t-s)^{-\alpha} \norm{w(s)}_{2n-1} \, ds$, hence $\norm{w(t)}_{2n-1} \leq C t^{-\alpha} \norm{w(0)}$ for $0 < t \leq 1$.
Inserting this bound in Duhamel's formula once more gives \eqref{c-eq:Vsmooth} and $\sup_{0 \leq t \leq 1} \norm{V(t) y_1 - V(t) y_2} \leq C \norm{y_1 - y_2}$.
Both estimates extend by density to~$H$.
Since $\cF$ is bounded, $V(1)$ maps bounded sets in $H$ into bounded sets in $H^\sigma$, and a solution with $y(0) \in H^s$, for $0 \leq s \leq 2n-1$, is continuous into $H^s$ at $t = 0$.
For $t > 0$ the solutions are continuous into $H^{2n}$ and differentiable into~$H$.

Fix $N$ and abbreviate $P = P_N$, $Q = Q_N$.
We want the high modes of a difference to be at most $a$ times its low modes, for a prescribed $0 < a \leq 1$.
We only need the following property of~$\cF$.

\begin{lemma}[Graph criterion]\label{c-lem:graph}
Suppose that there is a continuous function $\kappa \colon H^{2n-1} \times H^{2n-1} \to \RR$ and constants $K \geq 0$ and $0 < \eps \leq a/48$ such that
\begin{equation}\label{c-eq:cond}
\norm{\cF(y_1) - \cF(y_2) + \kappa(y_1, y_2) \, \p_x^{2n-1} (y_1 - y_2)} \leq K \norm{y_1 - y_2} + \eps \norm{y_1 - y_2}_{2n-1}
\end{equation}
for all $y_1, y_2 \in H^{2n-1}$.
Then, for every sufficiently large $N$, depending only on $n$, $a$ and $K$, there is a bounded map $\Phi \colon PH \to QH$ with $\Lip_H \Phi \leq a$, Lipschitz also into $H^\sigma$, such that
\[
\cG = \graph \Phi \andand V(t) \cG = \cG
\]
for all $t \geq 0$.
Also, for every $y \in H$ there exists $v \in \cG$ with
\begin{equation}\label{c-eq:trackV}
\norm{V(t) y - V(t) v} \leq C_N e^{-\beta_N t} \dist_H (y, \cG) , \qquad t \geq 0 .
\end{equation}
\end{lemma}

Condition \eqref{c-eq:cond} says that the equation for the difference of two solutions contains a real multiple of $\p_x^{2n-1}$, an error which costs $2n-1$ derivatives but has a small constant, and an error of order zero.
No bound on the scalar function $\kappa$ is required.

The proof follows the terminal-value argument of~\cite{Kuk}, in which the construction starts with zero high modes and prescribes the low modes at the final time,
\begin{equation}\label{c-eq:tvp}
Q y(0) = 0, \qquad P y(T) = p, \andand \Phi_T(p) = Q y(T) .
\end{equation}
We first show that this defines a graph for every $T$ and then pass to the limit.
The same terminal condition will select the tracking orbit.
The next four lemmas, Lemmas~\ref{c-lem:weighted}--\ref{c-lem:finite}, prepare the proof of Lemma~\ref{c-lem:graph}, which is given at the end of this subsection.

Both the graph and the tracking orbit are obtained by comparing two solutions of \eqref{c-eq:yeq}.
The comparison is made through the Dirichlet quotient of a weighted difference, which we introduce first.
For the rest of this subsection, we assume the hypothesis of Lemma~\ref{c-lem:graph}.
By $c_N$ and $C_N$ we denote positive constants which may depend on $n$ and $N$, on $\cF$, $a$, $K$, $\eps$, and on the weight $\mu$ introduced below, but not on the solutions or on the times involved; they may change from line to line.

Let $h = y_1 - y_2$ for two solutions of \eqref{c-eq:yeq} with initial values in $X = H^{n - 1/2}$.
By \eqref{c-eq:cond},
\begin{equation}\label{c-eq:heq}
h_t + A h + \kappa(t) \p_x^{2n-1} h = e(t) \andand \norm{e(t)} \leq K \norm{h(t)} + \eps \norm{h(t)}_{2n-1}
\end{equation}
for $t > 0$, where $\kappa(t) = \kappa(y_1(t), y_2(t))$.
Recall that $h$ is continuous into $X$ on $[0, \infty)$.

Let $g = \lambda_{N+1} - \lambda_N$ be the gap and $\theta = \lambda_N + g/2$ its midpoint.
We set
\[
\tm = \lambda_N + \tfrac{1}{3} g \andand \tp = \lambda_N + \tfrac{2}{3} g .
\]
That is, $[\tm, \tp]$ is the middle third of the gap.
Since the gaps are of order $N^{2n-1}$, the distance from $\theta$ to the spectrum of $A$ is comparable to~$\theta^{\alpha}$, where we recall that $\alpha = (2n-1)/2n$.
More precisely,
\begin{equation}\label{c-eq:spec}
(1 + \lambda_j)^{\alpha} \leq 2 \, |\lambda_j - \theta| , \qquad j \geq 0 .
\end{equation}
Indeed, for $j \geq 2$, we have
\[
\lambda_j - \lambda_{j-1} = j^{2n} \bigl( 1 - (1 - 1/j)^{2n} \bigr) \geq j^{2n} \bigl( 1 - (1 - 1/j)^{2} \bigr) \geq \tfrac{3}{2} j^{2n-1}
\andand
(1 + \lambda_j)^{\alpha} \leq \tfrac{5}{4} j^{2n-1} .
\]
Thus, $|\lambda_j - \theta| \geq g/2 \geq \tfrac{3}{4} (N+1)^{2n-1}$ covers $j \leq N+1$, and $\lambda_j - \theta \geq \lambda_j - \lambda_{j-1}$ covers $j \geq N+2$.

Now, we write $B = I + A$, so that $\norm{v}_{2n-1} = \norm{B^{\alpha} v}$ and $\norm{v}_X = \norm{B^{\alpha/2} v}$.
For a weight $0 < \mu \leq 1$, we set
\begin{equation}\label{c-eq:weight}
\Lambda_\mu = B^{\alpha/2} \, |A - \theta|^{-1/2} (P + \mu^{-1} Q), \qquad z = \Lambda_\mu h, \qquad
q = \frac{(A z, z)}{\norm{z}^2}, \andand d = \frac{\norm{(A - q) z}}{\norm{z}} .
\end{equation}
Here, the weight $\mu$ plays the role of a slope, since, by the identity in \eqref{c-eq:qtheta} below, we have $q \leq \theta$ if and only if $\norm{Qh}_X \leq \mu \norm{Ph}_X$.
Note that $\Lambda_\mu$ maps $X$ into $H^n$, which implies that the Dirichlet quotient $q$ is defined and continuous on $[0, \infty)$ as long as $h \neq 0$.
Also, we remark that the Fourier multiplier $\Lambda_\mu$ commutes with $A$ and $\p_x^{2n-1}$, and $\norm{\Lambda_\mu}_{H \to H} \leq \sqrt{2} / \mu$ by~\eqref{c-eq:spec}.

The following lemma relates the quotient $q$ to the sizes of the low and the high modes of~$h$.
Namely, the position of $q$ relative to the middle third $[\tm, \tp]$ determines which of the two dominates.

\begin{lemma}\label{c-lem:weighted}
Let $0 < \mu \leq 1$ and $h \in X \setminus \{0\}$, with $z$ and $q$ as in \eqref{c-eq:weight}.
Then,
\begin{equation}\label{c-eq:qtheta}
(q - \theta) \norm{z}^2 = \mu^{-2} \norm{Qh}_X^2 - \norm{Ph}_X^2
\andand
\norm{z}^2 \leq \frac{2}{g} \bigl( \mu^{-2} \norm{Qh}_X^2 + \norm{Ph}_X^2 \bigr) .
\end{equation}
Consequently,
\begin{equation}\label{c-eq:lowdom}
\norm{Qh}_X \leq \sqrt{2} \, \mu \norm{Ph}_X \qquad \text{if } q \leq \tp ,
\end{equation}
and
\begin{equation}\label{c-eq:highdom}
\norm{Ph}_X \leq \frac{\sqrt{2}}{\mu} \norm{Qh}_X \qquad \text{if } q \geq \tm .
\end{equation}
Moreover, a bound $\norm{Qh}_X \leq \varrho \norm{Ph}_X$ implies $\norm{Qh} \leq \varrho \norm{Ph}$.
\end{lemma}

\begin{proof}
Since $P$ and $Q$ commute with functions of $A$, we have
\[
P z = B^{\alpha/2} |A - \theta|^{-1/2} P h \andand Q z = \mu^{-1} B^{\alpha/2} |A - \theta|^{-1/2} Q h .
\]
Also, since $\lambda_N < \theta < \lambda_{N+1}$, the operator $A - \theta$ equals $- |A - \theta|$ on $PH$ and $|A - \theta|$ on $QH$.
Therefore, recalling that $\norm{v}_X = \norm{B^{\alpha/2} v}$, we obtain
\[
((A - \theta) z, z) = - \norm{\, |A - \theta|^{1/2} P z}^2 + \norm{\, |A - \theta|^{1/2} Q z}^2 = \mu^{-2} \norm{Qh}_X^2 - \norm{Ph}_X^2 .
\]
Since $((A - \theta) z, z) = (q - \theta) \norm{z}^2$ by the definition of $q$, this is the identity in \eqref{c-eq:qtheta}; note that the factor $B^{\alpha/2} |A - \theta|^{-1/2}$ in $\Lambda_\mu$ was chosen precisely so that the fixed norm of $X$ appears here.
Next, since $|\lambda_j - \theta| \geq g/2$ for all $j \geq 0$, the multiplier of $|A - \theta|^{-1}$ is at most $2/g$, and thus
\[
\norm{z}^2 = \norm{Qz}^2 + \norm{Pz}^2 \leq \frac{2}{g} \bigl( \mu^{-2} \norm{Qh}_X^2 + \norm{Ph}_X^2 \bigr) ,
\]
which is the inequality in \eqref{c-eq:qtheta}.

Now, note that $\theta_\pm = \theta \pm g/6$.
If $q \leq \tp$, then \eqref{c-eq:qtheta} gives
\[
\mu^{-2} \norm{Qh}_X^2 - \norm{Ph}_X^2 = (q - \theta) \norm{z}^2 \leq \frac{g}{6} \norm{z}^2 \leq \frac{1}{3} \bigl( \mu^{-2} \norm{Qh}_X^2 + \norm{Ph}_X^2 \bigr) ,
\]
that is, $\norm{Qh}_X^2 \leq 2 \mu^2 \norm{Ph}_X^2$, which is \eqref{c-eq:lowdom}.
Similarly, if $q \geq \tm$, then
\[
\mu^{-2} \norm{Qh}_X^2 - \norm{Ph}_X^2 = (q - \theta) \norm{z}^2 \geq - \frac{g}{6} \norm{z}^2 \geq - \frac{1}{3} \bigl( \mu^{-2} \norm{Qh}_X^2 + \norm{Ph}_X^2 \bigr) ,
\]
that is, $\norm{Ph}_X^2 \leq 2 \mu^{-2} \norm{Qh}_X^2$, which is \eqref{c-eq:highdom}.

Finally, the multiplier $(1 + \lambda_j)^{\alpha/2}$ of $B^{\alpha/2}$ increases with $j$.
Hence, if $\norm{Qh}_X \leq \varrho \norm{Ph}_X$, then
\[
(1 + \lambda_{N+1})^{\alpha/2} \norm{Qh} \leq \norm{Qh}_X \leq \varrho \norm{Ph}_X \leq \varrho \, (1 + \lambda_N)^{\alpha/2} \norm{Ph} ,
\]
and thus $\norm{Qh} \leq \varrho \norm{Ph}$.
\end{proof}

The next lemma is the main step.
It shows that, for large $N$, the quotient cannot pass from the lower third of the gap to the upper third, whatever the size of the coefficient $\kappa$.
It also gives a lower bound for a difference whose quotient stays below the upper third, which excludes vanishing in finite time.

\begin{lemma}[The quotient cannot cross the middle third]\label{c-lem:middle}
Let $h$ be the difference of two solutions of \eqref{c-eq:yeq} with initial values in $X$, and let $0 < \mu \leq 1$.
The following assertions hold as long as $h \neq 0$.
\begin{enumerate}
\item[(i)] Assume that
\begin{equation}\label{c-eq:small}
\eps \leq \frac{\mu}{12} \andand g \geq \frac{144 K^2}{\mu^2} .
\end{equation}
Then
\begin{equation}\label{c-eq:monotone}
q' \leq - d^2 \leq 0 \qquad \text{whenever } \tm \leq q \leq \tp .
\end{equation}
Consequently,
\begin{equation}\label{c-eq:nocross}
q(s) \leq \tm \quad \Longrightarrow \quad q(t) < \tp , \qquad t \geq s \geq 0 .
\end{equation}
\item[(ii)] We have
\begin{equation}\label{c-eq:lower}
q \leq \tp \ \text{ on } [s, t] \quad \Longrightarrow \quad \norm{z(t)} \geq e^{- C_N (1 + t - s)} \norm{z(s)} .
\end{equation}
\end{enumerate}
\end{lemma}

\begin{proof}
Applying $\Lambda_\mu$ to \eqref{c-eq:heq} gives $z_t + A z + \kappa \p_x^{2n-1} z = \Lambda_\mu e$.
Differentiate $q$ and $\log \norm{z}$ for $t > 0$.
Since $((A - q) z, z) = 0$, we get
\begin{equation}\label{c-eq:qid}
\tfrac{1}{2} q' + d^2 = \frac{(\Lambda_\mu e, (A - q) z)}{\norm{z}^2}
\andand
\frac{d}{dt} \log \norm{z} = - q + \frac{(\Lambda_\mu e, z)}{\norm{z}^2} .
\end{equation}
Note that the term $\kappa \p_x^{2n-1} z$ has disappeared since $\p_x^{2n-1}$ is skew-symmetric and commutes with~$A$, so that $(\p_x^{2n-1} z, z) = 0$ and $(\p_x^{2n-1} z, A z) = 0$.

To prove (i), suppose that $\tm \leq q \leq \tp$ at some time.
Then $|\lambda_j - q| \geq \tfrac{2}{3} |\lambda_j - \theta|$ for every $j$, and so
the square of the multiplier of $(A - q) \Lambda_\mu$ is at least $\tfrac{4}{9} (1 + \lambda_j)^{\alpha} |\lambda_j - \theta|$.
By $|\lambda_j - \theta| \geq g/2$ and \eqref{c-eq:spec}, this is at least $2g/9$ and at least $\tfrac{2}{9} (1 + \lambda_j)^{2\alpha}$.
Therefore,
\begin{equation}\label{c-eq:hbyz}
\norm{h} \leq \frac{3}{\sqrt{2g}} \norm{(A - q) z} \andand \norm{h}_{2n-1} \leq \frac{3}{\sqrt{2}} \, \norm{(A - q) z} .
\end{equation}
Together with \eqref{c-eq:heq} and the bound for $\Lambda_\mu$ stated after \eqref{c-eq:weight},
\[
\norm{\Lambda_\mu e} \leq \frac{\sqrt{2}}{\mu} \bigl( K \norm{h} + \eps \norm{h}_{2n-1} \bigr)
\leq \Bigl( \frac{3K}{\mu \sqrt{g}} + \frac{3 \eps}{\mu} \Bigr) \norm{(A - q) z} .
\]
By \eqref{c-eq:small}, we then have $\norm{\Lambda_\mu e} \leq \tfrac{1}{2} \norm{(A - q) z}$, and the first identity in \eqref{c-eq:qid} yields \eqref{c-eq:monotone}.
Hence, inside the middle third, the quotient is nonincreasing,
which implies \eqref{c-eq:nocross}.
Otherwise, there would be times ${s \leq s_1 < t_1 \leq t}$ with $q(s_1) = \tm$, $q(t_1) = \tp$, and $\tm \leq q \leq \tp$ in between, contradicting~\eqref{c-eq:monotone}.

To prove (ii), we use a cruder bound, which is also valid outside the middle third.
Denote $\gamma = {(1 + \alpha)/2} < 1$.
Since the multiplier of $\Lambda_\mu^{-1}$ is at most $(1 + \theta)^{1/2} (1 + \lambda_j)^{(1 - \alpha)/2}$, we have $\norm{h} + \norm{h}_{2n-1} \leq 2 (1 + \theta)^{1/2} \norm{B^{\gamma} z}$.
By interpolation and the identity, $\norm{A z}^2 = (q^2 + d^2) \norm{z}^2$,
\[
\norm{B^{\gamma} z} \leq \norm{z}^{1 - \gamma} \norm{B z}^{\gamma} \leq (1 + q + d)^{\gamma} \norm{z} .
\]
Hence, $\norm{\Lambda_\mu e} \leq C_N (1 + d)^{\gamma} \norm{z}$ as long as $q \leq \tp$.
Since $\gamma < 1$, the identities \eqref{c-eq:qid} and Young's inequality then give
\[
q' + d^2 \leq C_N \andand \frac{d}{dt} \log \norm{z} \geq - C_N (1 + d^2) .
\]
The first inequality bounds $\int_s^t d^2$ by $\tp + C_N (t - s)$.
Integrating the second, we get \eqref{c-eq:lower}.
Also note that a bounded Dirichlet quotient excludes vanishing in finite time.
\end{proof}

The next lemma converts Lemmas~\ref{c-lem:weighted} and~\ref{c-lem:middle} into the two estimates for the difference $h$ of two solutions on which the construction of the graph and of the tracking orbit is based.
The first applies when the quotient $q$ stays below the upper third of the gap, in particular when the two solutions have the same high modes initially; in this case, the high modes of $h$ remain dominated by its low modes, and the low modes decay at most exponentially.
The second applies when the two solutions have the same low modes at a final time~$T$; in this case, $h$ decays exponentially on $[0, T]$, at a rate proportional to~$\lambda_{N+1}$.

\begin{lemma}\label{c-lem:two}
Let $h$ be the difference of two solutions of \eqref{c-eq:yeq} with initial values in $X$, and let $0 < \mu \leq 1$ satisfy \eqref{c-eq:small}.
\begin{enumerate}
\item[(i)] Suppose that $h(0) \neq 0$ and that $q \leq \tp$ for as long as $h \neq 0$.
Then $h$ never vanishes, and
\begin{equation}\label{c-eq:below}
\norm{Q h(t)}_X \leq \sqrt{2} \, \mu \norm{P h(t)}_X \andand \norm{P h(t)} \geq c_N e^{- C_N t} \norm{P h(0)}
\end{equation}
for all $t \geq 0$.
Moreover, the assumption on $q$ holds if $h(0) \in PH$.
\item[(ii)] There is a constant $C_K$, depending only on $n$ and $K$, with the following property.
If
\begin{equation}\label{c-eq:Nlarge}
\lambda_{N+1} \geq 24 \, C_K / \mu^2
\end{equation}
and $P h(T) = 0$ for some $T \geq 0$, then
\begin{equation}\label{c-eq:terminal}
\norm{P h(0)}_X \leq \frac{\sqrt{2}}{\mu} \norm{Q h(0)}_X
\andand
\norm{h(t)}_X \leq e^{- \mu^2 \lambda_{N+1} t / 8} \norm{h(0)}_X
\end{equation}
for $0 \leq t \leq T$.
\end{enumerate}
\end{lemma}

\begin{proof}
To prove (i), suppose that $h(0) \neq 0$ and that $q \leq \tp$ for as long as $h \neq 0$.
By \eqref{c-eq:lower} and the continuity of $z$ in $H$, the difference never vanishes, and $\norm{z(t)} \geq e^{- C_N (1 + t)} \norm{z(0)}$.
Next, by Lemma~\ref{c-lem:weighted}, the first inequality in \eqref{c-eq:below} holds, and $\norm{h(t)} \leq \sqrt{3} \, \norm{P h(t)}$ since $\mu \leq 1$.
Since the multiplier of $\Lambda_\mu$ is at least $\theta^{-1/2}$ on $PH$ and at most $\sqrt{2} / \mu$, the lower bound for $\norm{z(t)}$ then implies the second inequality in \eqref{c-eq:below}.
Finally, if $h(0) \in PH$, then $z(0) \in PH$, so that $q(0) \leq \lambda_N < \tm$, and \eqref{c-eq:nocross} applies.

To prove (ii), suppose that $P h(T) = 0$.
If $h(T) \neq 0$, then $z(T) \in QH$ and $q(T) \geq \lambda_{N+1} > \tp$, and thus \eqref{c-eq:nocross} gives $q > \tm$ on $[0, T]$.
On the other hand, if $h$ first vanishes at $T_1 \leq T$, then again $q > \tm$ on $[0, T_1)$, since otherwise \eqref{c-eq:nocross} would keep $q$ below $\tp$ afterwards, and \eqref{c-eq:lower} would exclude the zero.
Hence, by \eqref{c-eq:highdom}, in both cases we have
\begin{equation}\label{c-eq:cone}
\norm{P h(t)}_X \leq \frac{\sqrt{2}}{\mu} \norm{Q h(t)}_X
\end{equation}
before the first zero of $h$.
Next, we set $\xi = B^{\alpha/2} h$ and test \eqref{c-eq:heq} by $B^{\alpha} h$.
The term with $\kappa$ cancels again, and
\[
\tfrac{1}{2} \frac{d}{dt} \norm{h}_X^2 + \norm{A^{1/2} \xi}^2 = (e, B^{\alpha} h) \leq \bigl( K \norm{\xi} + \eps \norm{h}_{2n-1} \bigr) \norm{h}_{2n-1} .
\]
By interpolation, we have $\norm{h}_{2n-1} = \norm{B^{\alpha/2} \xi} \leq \norm{\xi}^{1 - \alpha} \norm{B^{1/2} \xi}^{\alpha}$, where $\norm{B^{1/2} \xi}^2 = \norm{\xi}^2 + \norm{A^{1/2} \xi}^2$.
Thus, Young's inequality gives a constant $C_K$, depending only on $n$ and $K$, such that
\[
\tfrac{1}{2} \frac{d}{dt} \norm{h}_X^2 \leq - \tfrac{1}{2} \norm{A^{1/2} \xi}^2 + C_K \norm{h}_X^2 .
\]
Also, by \eqref{c-eq:cone} and $\mu \leq 1$, we have $\norm{A^{1/2} \xi}^2 \geq \lambda_{N+1} \norm{Q \xi}^2 \geq \tfrac{1}{3} \mu^2 \lambda_{N+1} \norm{\xi}^2$, where $\norm{\xi} = \norm{h}_X$.
If \eqref{c-eq:Nlarge} holds, then $C_K \leq \tfrac{1}{24} \mu^2 \lambda_{N+1}$, and therefore
\[
\tfrac{1}{2} \frac{d}{dt} \norm{h}_X^2 \leq - \tfrac{1}{8} \mu^2 \lambda_{N+1} \norm{h}_X^2 ,
\]
which gives the second estimate in \eqref{c-eq:terminal}.
Finally, the first estimate in \eqref{c-eq:terminal} is \eqref{c-eq:cone} at $t = 0$.
\end{proof}

From now on, we take $N$ so large that \eqref{c-eq:small} holds for $\mu = a/4$ and \eqref{c-eq:Nlarge} holds for $\mu = a$.
Since $\eps \leq a/48$, this is a restriction on $N$ which depends only on $n$, $a$ and $K$, and \eqref{c-eq:small} then also holds for $\mu = a$.
We use the weight $a/4$ for solutions starting in $PH$ and the weight $a$ at a terminal time.
Note that $\tfrac{1}{8} a^2 \lambda_{N+1} = \beta_N$.

Next, we fix a final time $T$ and solve the terminal-value problem \eqref{c-eq:tvp}.
The following lemma shows that the low modes at the time $T$ can be prescribed arbitrarily.
Consequently, the evolved low space $V(T) PH$ is a graph over $PH$, whose slope and size are bounded uniformly in~$T$.

\begin{lemma}[The graph at a finite time]\label{c-lem:finite}
Let $N$ be as chosen above, and let $T \geq 0$.
The map \mbox{$f_T \colon PH \to PH$} defined by $f_T(x) = P V(T) x$ is a bijection, and
\begin{equation}\label{c-eq:fT}
\norm{f_T(x_1) - f_T(x_2)} \geq c_N e^{- C_N T} \norm{x_1 - x_2} , \qquad x_1, x_2 \in PH .
\end{equation}
Moreover, the map $\Phi_T = Q V(T) f_T^{-1} \colon PH \to QH$ satisfies $V(T) PH = \graph \Phi_T$ and
\begin{equation}\label{c-eq:slopeT}
\norm{\Phi_T(p_1) - \Phi_T(p_2)}_X \leq \frac{\sqrt{2} \, a}{4} \norm{p_1 - p_2}_X , \qquad p_1, p_2 \in PH ,
\end{equation}
and the same bound holds with $\norm{\cdot}$ in place of $\norm{\cdot}_X$.
Finally,
\begin{equation}\label{c-eq:boundT}
\norm{\Phi_T(p)}_X \leq C \norm{\cF}_\infty , \qquad p \in PH ,
\end{equation}
where $C$ does not depend on $T$.
\end{lemma}

\begin{proof}
For a prescribed $p \in PH$, we want an initial value $x \in PH$ with $P V(T) x = p$.
For $x_1, x_2 \in PH$, let $h(t) = V(t) x_1 - V(t) x_2$.
Since $h(0) \in PH$, Lemma~\ref{c-lem:two}(i) with $\mu = a/4$ gives \eqref{c-eq:fT} and
\[
\norm{Q h(T)}_X \leq \frac{\sqrt{2} \, a}{4} \norm{P h(T)}_X .
\]
Next, we use the following observation, here and several times below: a continuous self-map of $PH$ with a positive lower Lipschitz bound is a bijection.
Indeed, such a map is injective, and its image is closed since preimages of Cauchy sequences are Cauchy.
Also, the image is open by invariance of domain, since $PH$ is finite dimensional.
Since it is also nonempty and $PH$ is connected, the image is all of $PH$.
In particular, $f_T(PH) = PH$.
Hence, the required initial value is $x = f_T^{-1}(p)$, and by the definition of $\Phi_T$, we have
\[
\Phi_T(p) = Q V(T) f_T^{-1}(p) \andand V(T) PH = \graph \Phi_T .
\]
Moreover, the preceding inequality for $Q h(T)$ is \eqref{c-eq:slopeT}, and the last assertion of Lemma~\ref{c-lem:weighted} gives the same bound with $\norm{\cdot}$ in place of $\norm{\cdot}_X$.
Finally, $Q x = 0$ eliminates the initial term in the high-mode Duhamel formula, so that
\[
\Phi_T(p) = \int_0^T e^{-(T-s)A} Q \cF(V(s) x) \, ds .
\]
It follows that
\[
\norm{\Phi_T(p)}_X \leq \norm{\cF}_\infty \int_0^\infty \norm{B^{\alpha/2} Q e^{-tA}}_{H \to H} \, dt \leq C \norm{\cF}_\infty ,
\]
which is \eqref{c-eq:boundT}.
Indeed, the integrand is at most $C t^{-\alpha/2}$ for $t \leq 1$ and at most $C e^{-(t-1)}$ for $t \geq 1$.
\end{proof}

We now prove Lemma~\ref{c-lem:graph}.

\begin{proof}[Proof of Lemma~\ref{c-lem:graph}]
Let $N$ be as chosen before Lemma~\ref{c-lem:finite}.
We first construct $\Phi$ as the limit of the maps $\Phi_T$ from Lemma~\ref{c-lem:finite} and prove that its graph is strictly invariant.
To this end, we compare the graphs at times $T + s$ and $T$ above the same $p \in PH$.
On the common time interval $[0, T]$, we consider
\[
y_1(t) = V(t + s) f_{T+s}^{-1}(p) \andand y_2(t) = V(t) f_T^{-1}(p) .
\]
At time $T$, the two values are $p + \Phi_{T+s}(p)$ and $p + \Phi_T(p)$, while at time zero, the first point belongs to $\graph \Phi_s$ and the second to $PH$.
In particular, for $h = y_1 - y_2$, we have
\[
P h(T) = 0 \andand Q h(0) = \Phi_s(P y_1(0)) .
\]
We write $\norm{\Phi_s}_\infty = \sup_p \norm{\Phi_s(p)}_X$.
Then the terminal estimate \eqref{c-eq:terminal} with $\mu = a$ gives $\norm{h(0)}_X \leq (2/a) \norm{\Phi_s}_\infty$ and
\[
\norm{\Phi_{T+s}(p) - \Phi_T(p)}_X = \norm{h(T)}_X \leq e^{-\beta_N T} \norm{h(0)}_X .
\]
Thus, by \eqref{c-eq:boundT}, we have the uniform Cauchy estimate
\begin{equation}\label{c-eq:cauchy}
\sup_{s \geq 0} \norm{\Phi_{T+s} - \Phi_T}_\infty \leq \frac{C}{a} \norm{\cF}_\infty \, e^{-\beta_N T} .
\end{equation}
Hence, completeness gives a uniform limit on all of $PH$, and we set
\[
\Phi = \lim_{T \to \infty} \Phi_T \andand \cG = \graph \Phi .
\]
%Since the uniform bound in \eqref{c-eq:boundT} and the slope bound \eqref{c-eq:slopeT}, in both norms, pass to the limit, the map $\Phi$ is bounded and $\Lip_H \Phi \leq \sqrt{2} \, a / 4 \leq a$.
Passing to the limit in \eqref{c-eq:slopeT} and~\eqref{c-eq:boundT}, we see that $\Phi$ is bounded and satisfies the same Lipschitz estimate in both $H$ and $X$. In particular, $\Lip_H \Phi \leq \sqrt{2}a/4 \leq a$. 

To prove the invariance, we fix $t \geq 0$ and $x \in PH$ and write $\zeta_T = V(t) (x + \Phi_T(x))$.
By the semiflow property, we have
\[
\zeta_T \in V(t) V(T) PH = \graph \Phi_{T+t} ,
\]
that is, $Q \zeta_T = \Phi_{T+t}(P \zeta_T)$.
Also, by continuity, $\zeta_T \to \zeta = V(t)(x + \Phi(x))$ as $T \to \infty$.
Thus, the uniform convergence and the Lipschitz bound yield $Q \zeta = \Phi(P \zeta)$, which proves $V(t) \cG \subset \cG$.

For the reverse inclusion, we consider the map $x \mapsto P V(t)(x + \Phi(x))$ on $PH$.
Let $h$ be the difference of two such graph trajectories.
Since both stay in $\cG$, we have $\norm{Qh}_X \leq (\sqrt{2} \, a / 4) \norm{Ph}_X$ at all times.
With the weight $\mu = a$, the identity in \eqref{c-eq:qtheta} gives $(q - \theta) \norm{z}^2 \leq - \tfrac{7}{8} \norm{Ph}_X^2$.
Thus, $q < \theta$, and Lemma~\ref{c-lem:two}(i) yields
\begin{equation}\label{c-eq:graphlower}
\norm{P h(t)} \geq c_N e^{- C_N t} \norm{P h(0)} .
\end{equation}
As shown in the proof of Lemma~\ref{c-lem:finite}, a continuous self-map of $PH$ with such a lower Lipschitz bound is a bijection, and thus the low-coordinate map is bijective.
Since its image is all of $PH$, the inclusion just proved gives $V(t) \cG = \cG$.
Moreover, the restriction of $V(t)$ to $\cG$ is bijective, and thus each graph point lies on a unique complete graph trajectory.

We next prove the tracking estimate \eqref{c-eq:trackV} and the Lipschitz continuity of $\Phi$ into $H^\sigma$, which are the remaining assertions of the lemma.
First, we fix $y \in X$.
For $T > 0$, the point of $\cG$ over $P V(T) y$ is known explicitly, and its unique preimage on $\cG$ is
\begin{equation}\label{c-eq:vT}
v_T = (V(T)|_{\cG})^{-1} \bigl( P V(T) y + \Phi(P V(T) y) \bigr) .
\end{equation}
Then $h(t) = V(t) y - V(t) v_T$ satisfies $P h(T) = 0$, and thus the terminal estimate \eqref{c-eq:terminal} with $\mu = a$ gives $\norm{P(y - v_T)}_X \leq (\sqrt{2}/a) \norm{Q(y - v_T)}_X$.
Since $Q v_T = \Phi(P v_T)$, we get
\begin{align*}
\norm{Q(y - v_T)}_X &\leq \norm{Q y - \Phi(P y)}_X + \tfrac{1}{4} \sqrt{2} \, a \, \norm{P(y - v_T)}_X \\
&\leq \norm{Q y - \Phi(P y)}_X + \tfrac{1}{2} \norm{Q(y - v_T)}_X ,
\end{align*}
which is where the two weights are used.
Also, since $Q w = \Phi(P w)$ for every $w \in \cG$, we have
\[
\norm{Q y - \Phi(P y)}_X \leq \norm{Q(y - w)}_X + \tfrac{1}{4} \sqrt{2} \, a \, \norm{P(y - w)}_X \leq \sqrt{9/8} \, \norm{y - w}_X .
\]
Taking the infimum over $w$ and using \eqref{c-eq:terminal}, we obtain
\[
\norm{V(t) y - V(t) v_T}_X \leq \frac{4}{a} e^{-\beta_N t} \dist_X (y, \cG), \qquad 0 \leq t \leq T .
\]
At $t = 0$, this bounds $v_T$ independently of~$T$.
Thus, we may choose $T_j \to \infty$ so that $P v_{T_j} \to x$ in the finite-dimensional space $PH$, and then $v_{T_j} \to v = x + \Phi(x)$ in $H$.
For every fixed $t$, the estimate holds for all sufficiently large~$j$.
Since the $X$ norm is lower semicontinuous under convergence in $H$, passing to the limit gives
\begin{equation}\label{c-eq:trackX}
\norm{V(t) y - V(t) v}_X \leq \frac{4}{a} e^{-\beta_N t} \dist_X (y, \cG) , \qquad t \geq 0 .
\end{equation}

We now pass to initial values in $H$.
Let $y \in H$.
We apply \eqref{c-eq:trackX} to $V(1) y \in X$ and denote by $v \in \cG$ the point for which $V(1) v$ is the resulting tracking point.
Since $V(1) \cG = \cG$, the estimate \eqref{c-eq:Vsmooth} gives
\[
\dist_X (V(1) y, \cG) \leq \inf_{w \in \cG} \norm{V(1) y - V(1) w}_X \leq C \dist_H (y, \cG) ,
\]
which proves \eqref{c-eq:trackV} for $t \geq 1$.
For $0 \leq t \leq 1$, it suffices to bound $\norm{y - v}$.
By \eqref{c-eq:graphlower} at $t = 1$, two points $w, v \in \cG$ satisfy $\norm{w - v} \leq 2 \norm{P(w - v)} \leq C_N \norm{V(1) w - V(1) v}$.
Hence,
\[
\norm{y - v} \leq \norm{y - w} + C_N \bigl( \norm{V(1) w - V(1) y} + \norm{V(1) y - V(1) v} \bigr)
\leq C_N \norm{y - w} + C_N \dist_H (y, \cG),
\]
and we take the infimum over $w \in \cG$.

It remains to consider the $H^\sigma$ norm on the graph.
Applying \eqref{c-eq:Vsmooth} and \eqref{c-eq:graphlower} on $[-1, 0]$ to the difference $h$ of two complete trajectories in $\cG$, we get
\[
\norm{h(0)}_\sigma \leq C \norm{h(-1)} \leq 2 C \norm{P h(-1)} \leq C_N \norm{P h(0)} .
\]
Thus, $\Phi$ is Lipschitz into $H^\sigma$, and the proof of Lemma~\ref{c-lem:graph} is complete.
\end{proof}

\subsection{The graph in the original coordinates}\label{c-sec:original}
Lemma~\ref{c-lem:graph} gives an inertial manifold $\cG$ for the equation \eqref{c-eq:yeq} in the variable $y$.
Proposition~\ref{c-prop:prepared}, however, concerns the original variable: it requires a flow which agrees with $S_0(t)$ on $\cU$ and a graph over the low Fourier modes of $u$, not of $y$.
We now determine which properties of the change of variables allow us to pass from one to the other.
Let $u = \Psi(y)$, where $\Psi$ is bi-Lipschitz on $H$ and maps $H^\sigma$ into itself Lipschitz continuously on bounded sets, and define
\begin{equation}\label{c-eq:SPsi}
S(t) = \Psi V(t) \Psi^{-1} \andand \cM_N = \Psi(\cG) .
\end{equation}
Two conditions are needed.
First, $S(t)$ must be a prepared flow; to obtain \eqref{c-eq:agree}, it suffices that
\begin{equation}\label{c-eq:commute}
\Psi^{-1} S_0(t) u = V(t) \Psi^{-1} u , \qquad u \in \cU , \quad t \geq 0 .
\end{equation}
Second, the set $\cM_N$ must again be a graph over $PH$.
This is not automatic, since an invertible change of variables can turn a graph into a set with several points over the same low modes; the implication \eqref{c-eq:lowcoord} below excludes this possibility.
The following proposition asserts that these two conditions suffice.

\begin{proposition}\label{c-prop:original}
Let $\Psi$ be as above.
Assume the hypothesis of Lemma~\ref{c-lem:graph} and \eqref{c-eq:commute}, and let $N$ be so large that the conclusions of Lemma~\ref{c-lem:graph} hold.
Suppose that
\begin{equation}\label{c-eq:lowcoord}
\norm{Q(y_1 - y_2)} \leq a \norm{P(y_1 - y_2)} \quad \Longrightarrow \quad \norm{P(y_1 - y_2)} \leq C_N \norm{P(\Psi(y_1) - \Psi(y_2))}
\end{equation}
for all $y_1, y_2 \in H$.
Then $S(t)$ and $\cM_N$ in \eqref{c-eq:SPsi} have all the properties stated in Proposition~\ref{c-prop:prepared} for this~$N$.
\end{proposition}

\begin{proof}
\emph{Step~1.}
We first show that $\cM_N$ is a graph over the original low modes.
For $x \in PH$, we write $J(x) = P \Psi(x + \Phi(x))$.
Since $\Lip_H \Phi \leq a$, any two points on $\cG$ satisfy the premise of \eqref{c-eq:lowcoord}, and thus
\[
\norm{x - x'} \leq C_N \norm{J(x) - J(x')} .
\]
As shown in the proof of Lemma~\ref{c-lem:finite}, a continuous self-map of $PH$ with such a lower Lipschitz bound is a bijection.
Hence, the map $J$ is a bi-Lipschitz bijection of $PH$, and thus
\begin{equation}\label{c-eq:phiN}
\cM_N = \graph \varphi_N , \qquad \text{where } \varphi_N = Q \Psi (I + \Phi) J^{-1} .
\end{equation}
This gives the Lipschitz estimates in $H$ and $H^\sigma$ stated in Proposition~\ref{c-prop:prepared}.

\smallskip
\noindent\emph{Step~2.}
Next, we verify the properties of the flow $S(t)$.
First, applying $\Psi$ to \eqref{c-eq:commute} gives \eqref{c-eq:agree}.
Also, for a bounded ball $D \subset H$, the set $V(1) \Psi^{-1} D$ is bounded in $H^\sigma$.
Thus, for $u, v \in D$, the estimate \eqref{c-eq:Vsmooth} gives
\[
\norm{S(1) u - S(1) v}_\sigma \leq C_D \norm{V(1) \Psi^{-1} u - V(1) \Psi^{-1} v}_\sigma \leq C_D' \norm{u - v} ,
\]
which is \eqref{c-eq:smooth}.
Moreover, the strict invariance follows from $S(t) \cM_N = \Psi V(t) \cG = \Psi(\cG)$.
Finally, let $v \in \cG$ track $\Psi^{-1} u$ as in \eqref{c-eq:trackV}.
Then
\begin{align*}
\norm{S(t) u - S(t) \Psi(v)} &\leq C_N \Lip(\Psi) \, e^{-\beta_N t} \dist_H (\Psi^{-1} u, \cG) \\
&\leq C_N \Lip(\Psi) \Lip(\Psi^{-1}) \, e^{-\beta_N t} \dist_H (u, \cM_N) ,
\end{align*}
which proves \eqref{c-eq:trackS} with the point $\Psi(v) \in \cM_N$.
\end{proof}

Proposition~\ref{c-prop:original} reduces the proof of Proposition~\ref{c-prop:prepared}, and hence of Theorem~\ref{c-thm:main}, to a single construction, which is carried out in Section~\ref{c-sec:prepare}.
Namely, it remains to construct a change of variables $\Psi$ as above and a right-hand side $\cF$ as in \eqref{c-eq:yeq}, and to choose a slope $0 < a \leq 1$, such that the following \emph{preparation conditions} hold:
\begin{enumerate}
\item[(i)] the commutation relation \eqref{c-eq:commute}, which gives the original dynamics on $\cU$;
\item[(ii)] the implication \eqref{c-eq:lowcoord} for every sufficiently large $N$, which ensures that the original low modes parametrize the graph;
\item[(iii)] the condition \eqref{c-eq:cond} with $\eps \leq a/48$.
\end{enumerate}
Since Proposition~\ref{c-prop:prepared} asserts the existence of a single prepared flow, the same pair $(\Psi, \cF)$ must work for every sufficiently large~$N$.

\section{Preparing the equation on the circle}\label{c-sec:prepare}

\subsection{Removing the variable part of the coefficient}\label{c-sec:conj}
We first identify the term in \eqref{c-eq:main} which needs to be changed, and then we replace its variable coefficient by a constant by means of a conjugation.
On $\cU$, we have $\norm{u}_\sigma < R$ for some fixed $R$.
Hence, the derivatives of $u$ up to order $2n-1$ take values in a fixed interval, and the same holds for the derivatives of $p$ when $\norm{p}_\sigma \leq 2R$.
Let $L$ bound $f$ and its derivatives up to order two on the corresponding cube in $\RR^{2n}$.
We write $\p_k f$ for the derivative of $f$ in the argument which holds $\p_x^k u$, where $0 \leq k \leq 2n-1$, and $\p_k f[v] = (\p_k f)(v, \p_x v, \ldots, \p_x^{2n-1} v)$.
Then, for $u_1, u_2$ with $\norm{u_i}_\sigma < R$ and $w = u_1 - u_2$, we have
\begin{equation}\label{c-eq:lin}
f[u_1] - f[u_2] = \sum_{k=0}^{2n-1} \delta_k \, \p_x^k w , \qquad \text{where } \delta_k = \int_0^1 \p_k f[u_\tau] \, d\tau
\end{equation}
and $u_\tau = u_2 + \tau w$.
The terms with $k \leq 2n-2$ cost less than the spectral gap, while the top coefficient $\delta_{2n-1}$ is not small; this is the term which competes with the gap.

Next, we split the top coefficient at a frequency $m$, which is to be fixed independently of~$N$.
Namely, we set $p = P_m u$ and
\begin{equation}\label{c-eq:Tp}
T_p = b_p \, \p_x^{2n-1} , \qquad \text{where } b_p = \p_{2n-1} f[p] .
\end{equation}
Then \eqref{c-eq:main} becomes
\begin{equation}\label{c-eq:split}
u_t + (A + T_p) u = - H_0(u) , \qquad \text{where } H_0(u) = f[u] - T_p u .
\end{equation}
The part of order $2n-1$ of the right side is small.
Indeed, the high modes are small in $C^{2n-1}$, i.e.,
\begin{equation}\label{c-eq:tail}
\norm{Q_m v}_{C^{2n-1}} \lesssim \sum_{|j| > m} |j|^{2n-1} |\hat v_j| \lesssim m^{-1/4} \norm{v}_\sigma ,
\end{equation}
since $\sigma - (2n-1) - 1/2 = 1/4$.
With $p_i = P_m u_i$, the identity \eqref{c-eq:lin} gives
\[
H_0(u_1) - H_0(u_2) = \sum_{k=0}^{2n-2} \delta_k \, \p_x^k w + (\delta_{2n-1} - b_{p_1}) \p_x^{2n-1} w - (b_{p_1} - b_{p_2}) \p_x^{2n-1} u_2 .
\]
Since $u_\tau - p_1 = Q_m u_\tau - (1 - \tau) P_m w$, we have $\norm{\delta_{2n-1} - b_{p_1}}_{L^\infty} \leq C m^{-1/4} + C_m \norm{w}$ by \eqref{c-eq:tail}, and also $\norm{b_{p_1} - b_{p_2}}_{L^\infty} \leq C_m \norm{w}$.
Moreover, the sum is bounded by $C \norm{w}_{2n-2}$, and by interpolation, $C \norm{w}_{2n-2} \leq m^{-1/4} \norm{w}_{2n-1} + C_m \norm{w}$.
Therefore,
\begin{equation}\label{c-eq:H0}
\norm{H_0(u_1) - H_0(u_2)} \leq C m^{-1/4} \norm{w}_{2n-1} + C_m \norm{w} .
\end{equation}
Here and below, $C$ is independent of $m$ and $N$, and $C_m$ is independent of~$N$.

The remaining difficulty is the term $T_p u$.
Its coefficient depends only on finitely many Fourier coefficients of $u$; however, it is a function of $x$, so that $T_p$ couples the low and high modes, and it is as large as~$\p_{2n-1} f$.
We would like to keep only the mean of the coefficient, i.e., the operator
\begin{equation}\label{c-eq:Dp}
D_p = \bar b_p \, \p_x^{2n-1} , \qquad \text{where } \bar b_p = \frac{1}{2\pi} \int_{\TT} b_p \, dx .
\end{equation}
Indeed, a real multiple of $\p_x^{2n-1}$ is exactly what \eqref{c-eq:cond} allows, for every $N$ and whatever the size of~$\bar b_p$.

We replace the coefficient $b_p$ by its mean $\bar b_p$ by a conjugation, up to an operator of order $2n-2$.
Namely, we use the variable $y = U_p u$, where the operator $U_p$ must fix the first $m$ modes so that we can recover $p$ from $y$.
Moreover, its inverse is chosen positive and bounded above by the identity so that the graph can still be parametrized by the original low modes.

\begin{lemma}\label{c-lem:conj}
For $p \in P_m H$ with $\norm{p}_\sigma \leq 2R$, there is a self-adjoint invertible operator $U_p$ on $H$ leaving the first $m$ modes fixed, with
\begin{equation}\label{c-eq:conj}
U_p P_m = P_m U_p = P_m \andand U_p (A + T_p) U_p^{-1} = A + D_p + E_p
\end{equation}
on $H^{2n}$, where $E_p$ is bounded from $H^{2n-2}$ to $H$.
For fixed $m$, $U_p^{\pm 1}$ are smooth in $p$ on $H^s$ for $0 \leq s \leq 2n$, and $E_p$ is smooth in $p$ as an operator from $H^{2n-2}$ to $H$.
Moreover, we have the uniform bounds
\begin{equation}\label{c-eq:Ubounds}
0 < c I \leq U_p^{-1} \leq I \ \text{ on } H
\andand
\norm{U_p^{\pm 1} v}_{2n-1} \leq C \norm{v}_{2n-1} + C_m \norm{v} .
\end{equation}
Here, the constants $c > 0$ and $C$ depend only on $n$, $R$ and~$f$, while all other bounds may depend on~$m$.
\end{lemma}

\begin{proof}
\emph{Step~1.}
First, we conjugate $A + T_p$ by a multiplication.
We choose the multiplier so that the variable part of the coefficient $b_p$ cancels, at the cost of an operator of order $2n-2$.
Let $\phi_p$ be the periodic function with mean zero such that $2n \, \p_x \phi_p = (-1)^n (b_p - \bar b_p)$.
Since $e^{\phi} \p_x e^{-\phi} = \p_x - \p_x \phi$ and $A = (-1)^n \p_x^{2n}$, we have
\begin{equation}\label{c-eq:mult}
\begin{aligned}
e^{\phi_p} (A + T_p) e^{-\phi_p} &= (-1)^n (\p_x - \p_x \phi_p)^{2n} + b_p (\p_x - \p_x \phi_p)^{2n-1} \\
&= A + \bigl( b_p - (-1)^n 2n \, \p_x \phi_p \bigr) \p_x^{2n-1} + E_p^0 = A + D_p + E_p^0 ,
\end{aligned}
\end{equation}
where $E_p^0$ is a differential operator of order $2n-2$ with smooth coefficients.
Thus, a multiplication replaces the coefficient by its mean; compare the changes of variables in \cite{K03, KZ1}.

\smallskip
\noindent\emph{Step~2.}
Next, we define $U_p$ and prove the first bound in \eqref{c-eq:Ubounds}.
The multiplication by $e^{\phi_p}$ neither fixes the first $m$ modes nor has an inverse bounded above by the identity.
We therefore add a constant to the exponent and cut it off by the projection~$Q_m$.
Since the function $\phi_p$ has a zero, we have $\norm{\phi_p}_{L^\infty} \leq \int_{\TT} |\p_x \phi_p| \, dx \leq 2\pi L / n$ on the parameter ball.
Thus, denoting $M = 2\pi L / n$ and $\psi = \phi_p + M$, we have $0 \leq \psi \leq 2M$, and we set
\[
K_p = Q_m \psi Q_m \andand U_p = e^{K_p} .
\]
Then the projections ensure $U_p P_m = P_m U_p = P_m$, while the shift ensures $0 \leq K_p \leq 2M I$ on $H$, so that $c = e^{-2M}$ works in \eqref{c-eq:Ubounds}.

\smallskip
\noindent\emph{Step~3.}
Next, we compare $U_p$ with the multiplication by $e^{\psi}$ and prove the second bound in \eqref{c-eq:Ubounds}.
The two operators differ by a smoothing operator, whose norm may depend on $m$.
Indeed, the difference $F = \psi - K_p = P_m \psi Q_m + \psi P_m$ and its adjoint map $H$ into $H^{2n}$, since each term contains a projection onto finitely many smooth modes, and Duhamel's formula gives
\[
U_p^{\pm 1} = e^{\pm \psi} + \cS^{\pm} , \qquad \text{where } \cS^{\pm} = \mp \int_0^1 e^{\pm (1-t) K_p} F e^{\pm t \psi} \, dt .
\]
Since $K_p$ and the multiplication by $\psi$ are bounded on $H^{2n}$, the operators $\cS^{\pm}$ and their adjoints map $H$ into $H^{2n}$ with norms at most~$C_m$.
For the multiplication, the Leibniz rule gives $\norm{\p_x^{2n-1} (e^{\pm \psi} v)} \leq e^{2M} \norm{\p_x^{2n-1} v} + C_m \norm{v}_{2n-2}$.
Interpolating $\norm{v}_{2n-2}$ between $\norm{v}_{2n-1}$ and $\norm{v}$ then gives the second bound in \eqref{c-eq:Ubounds}.

\smallskip
\noindent\emph{Step~4.}
Finally, we verify the conjugation identity in \eqref{c-eq:conj}.
By Step~3, it differs from \eqref{c-eq:mult} only by operators which are bounded on $H$.
Indeed, we have
\[
U_p (A + T_p) U_p^{-1} = e^{\psi} (A + T_p) e^{-\psi} + e^{\psi} (A + T_p) \cS^{-} + \cS^{+} (A + T_p) U_p^{-1} .
\]
Here, the first term is given by \eqref{c-eq:mult}, since the constant $M$ cancels, while the second term is bounded on $H$, and the same holds for the third term after moving $A + T_p$ onto $(\cS^{+})^*$ by duality.
This yields \eqref{c-eq:conj} with $E_p - E_p^0$ bounded on $H$.
Since all the operators are built from $b_p$ and $\phi_p$, which depend smoothly on the finitely many coefficients of $p$ with values in every $C^k(\TT)$, the lemma is proven.
\end{proof}

\subsection{The equation in the new coordinates}\label{c-sec:newcoord}
For $\norm{u}_\sigma < R$, we set
\begin{equation}\label{c-eq:new}
y = U_p u , \qquad \text{where } p = P_m u .
\end{equation}
Since $P_m U_p = P_m$, the inverse on this set is given by
\begin{equation}\label{c-eq:inverse}
P_m y = p \andand u = U_p^{-1} y .
\end{equation}
Let $\cY$ be the image of the ball $\{ \norm{u}_\sigma < R \}$ under \eqref{c-eq:new}.
For two points of $\cY$, we write $h = y_1 - y_2$ and $w = u_1 - u_2$.
Then $w = U_{p_1}^{-1} h + (U_{p_1}^{-1} - U_{p_2}^{-1}) y_2$ and $\norm{p_1 - p_2} \leq \norm{h}$, and thus Lemma~\ref{c-lem:conj} gives
\begin{equation}\label{c-eq:wh}
\norm{w}_s \leq C_m \norm{h}_s \quad \text{for } 0 \leq s \leq 2n-1 \andand \norm{w}_{2n-1} \leq C \norm{h}_{2n-1} + C_m \norm{h} .
\end{equation}

Along a trajectory in $\cU$, the solution is classical for $t > 0$, and thus
\[
\dot p = - P_m \bigl( A u + f[u] \bigr) =: \ell(u) \andand y_t = U_p u_t + \p_p U_p [\ell(u)] u .
\]
Combining \eqref{c-eq:split} and \eqref{c-eq:conj}, we arrive at
\begin{equation}\label{c-eq:prepared}
y_t + A y + D_p y = R(y) , \qquad \text{where } R(y) = \p_p U_p [\ell(u)] u - E_p y - U_p H_0(u) .
\end{equation}
Here, the left side has the form required in \eqref{c-eq:cond}.
On the right side, the term $U_p H_0(u)$ carries the small part of order $2n-1$ from \eqref{c-eq:H0}, while the other two terms are of lower order.

\subsection{Construction of the global coordinate map}\label{c-sec:Psi}
The formulas \eqref{c-eq:inverse} recover $u$ from $y$ only on the set $\cY$.
We now extend them to a map $\Psi$ defined on all of $H$, using a smooth bounded replacement of the identity.
Let $\eta \colon \RR \to [0,1]$ be a smooth function equal to one on $(-\infty, 1]$ and zero on $[2, \infty)$.
On a Hilbert space $Z$, we set
\begin{equation}\label{c-eq:rho}
\rho_r^Z(x) = x \int_0^1 \eta \bigl( t \norm{x}_Z / r \bigr) \, dt .
\end{equation}
The radial length at radius $s$ is $\int_0^s \eta(t/r) \, dt$.
Since its derivative and its ratio to $s$ are at most one, we have
\[
\rho_r^Z(x) = x \ \text{ if } \norm{x}_Z \leq r, \qquad \norm{\rho_r^Z(x)}_Z \leq 2r, \andand \Lip_Z \rho_r^Z \leq 1 .
\]
Next, we set $r = e^{2M} R$, so that $\norm{y} < r$ on $\cY$ by \eqref{c-eq:Ubounds}.
For arbitrary $y \in H$, we use the parameter
\begin{equation}\label{c-eq:param}
p(y) = \rho_R^{H^\sigma} (P_m y)
\end{equation}
and define the extension
\begin{equation}\label{c-eq:Psi}
\Psi(y) = y + \bigl( U_{p(y)}^{-1} - I \bigr) \rho_r^H(y) .
\end{equation}
The two cutoffs in \eqref{c-eq:Psi} are inactive on $\cY$; in particular, $\Psi(y) = u$ there.
Moreover,
\begin{equation}\label{c-eq:Psiprop}
P_m \Psi(y) = P_m y \andand \norm{U_{p(y)}^{-1} - I}_{H \to H} \leq 1 - c .
\end{equation}

\smallskip
\noindent\emph{Inverting $\Psi$.}
Given $u \in H$, the first identity forces $p(y) = \rho_R^{H^\sigma}(P_m u)$.
With this value of $p$ fixed, we solve
\[
y = u - (U_p^{-1} - I) \rho_r^H(y) .
\]
The right side is a contraction with constant $1 - c$ by \eqref{c-eq:rho} and \eqref{c-eq:Psiprop}, and it is uniformly Lipschitz in $u$ since $P_m$ has finite rank and $\rho_r^H$ is bounded.
Hence, the inverse is globally Lipschitz.
Also, on bounded subsets of $H^\sigma$, the map $\rho_r^H$ is Lipschitz in $H^\sigma$ by its radial formula \eqref{c-eq:rho}, and thus the same holds for $\Psi$ by Lemma~\ref{c-lem:conj}.
Thus, $\Psi$ is bi-Lipschitz on $H$ and maps $H^\sigma$ into itself Lipschitz continuously on bounded sets, as required in Section~\ref{c-sec:original}.

\subsection{Construction of the prepared nonlinearity}\label{c-sec:F}
Next, we construct the right-hand side $\cF$ of \eqref{c-eq:yeq}.
By \eqref{c-eq:prepared}, it must agree with $R(y) - D_p y$ on $\cY$, and we extend the two terms to all of $H^{2n-1}$ separately.

\smallskip
\noindent\emph{The remainder $R$.}
We claim that, for $y_1, y_2 \in \cY$, we have
\begin{equation}\label{c-eq:Rest}
\norm{R(y_1)} \leq C_m \andand \norm{R(y_1) - R(y_2)} \leq C m^{-1/4} \norm{h}_{2n-1} + C_m \norm{h} .
\end{equation}
First, by \eqref{c-eq:H0}, \eqref{c-eq:Ubounds} and \eqref{c-eq:wh}, we have
\[
\norm{U_{p_1} H_0(u_1) - U_{p_2} H_0(u_2)} \leq e^{2M} \norm{H_0(u_1) - H_0(u_2)} + C_m \norm{h} \leq C m^{-1/4} \norm{h}_{2n-1} + C_m \norm{h} .
\]
Next, the term $E_p y$ contributes $C_m \norm{h}_{2n-2}$.
For the first term in \eqref{c-eq:prepared}, we need a bound on $\ell$ which costs fewer than $2n-1$ derivatives.
The linear part satisfies $\norm{P_m A w} \leq m^{2n} \norm{w}$, and the terms with $k \leq 2n-2$ in \eqref{c-eq:lin} are bounded by $C \norm{w}_{2n-2}$.
For the top term, let $\zeta \in P_m H$ with $\norm{\zeta} = 1$.
Since the coefficient $\delta_{2n-1}$ in \eqref{c-eq:lin} is bounded in the algebra $H^{\sigma - (2n-1)} = H^{3/4}$, we get
\[
|(\delta_{2n-1} \p_x^{2n-1} w, \zeta)| = |(\p_x^{2n-1} w, \delta_{2n-1} \zeta)| \leq \norm{\p_x^{2n-1} w}_{-3/4} \norm{\delta_{2n-1} \zeta}_{3/4} \leq C_m \norm{w}_{2n - 7/4} ,
\]
and thus $\norm{\ell(u_1) - \ell(u_2)} \leq C_m \norm{w}_{2n-7/4}$.
Then, by Lemma~\ref{c-lem:conj} and \eqref{c-eq:wh}, the first two terms in \eqref{c-eq:prepared} contribute at most $C_m \norm{h}_{2n-7/4}$.
Finally, interpolation gives $C_m \norm{h}_{2n-7/4} \leq m^{-1/4} \norm{h}_{2n-1} + C_m' \norm{h}$, which proves \eqref{c-eq:Rest}.

The smallness in \eqref{c-eq:Rest} comes from \eqref{c-eq:tail}, which is not available on all of $H^{2n-1}$.
Therefore, instead of an explicit cutoff, we use Kirszbraun's theorem \cite{Kir, Val}: a map from a subset of a Hilbert space into a Hilbert space with Lipschitz constant one extends to the whole space with Lipschitz constant one.
The expression $( 2 C^2 m^{-1/2} \norm{v}_{2n-1}^2 + 2 C_m^2 \norm{v}^2 )^{1/2}$ is a Hilbert norm on $H^{2n-1}$ which dominates the right side of \eqref{c-eq:Rest}.
Thus, we may extend $R$ from $\cY$ with respect to this norm and then compose the extension with the metric projection of $H$ onto the closed ball of radius $\sup_{\cY} \norm{R}$, which is nonexpansive.
In this way, we obtain a bounded map $\tR \colon H^{2n-1} \to H$ with $\tR = R$ on $\cY$ and
\begin{equation}\label{c-eq:Rext}
\norm{\tR(y_1) - \tR(y_2)} \leq C m^{-1/4} \norm{y_1 - y_2}_{2n-1} + C_m \norm{y_1 - y_2} , \qquad y_1, y_2 \in H^{2n-1} .
\end{equation}

\smallskip
\noindent\emph{The term $D_p y$.}
By \eqref{c-eq:cond}, the operator $D_p$ applied to a difference is harmless; however, a derivative falling on a cutoff or on the parameter is not.
Let $r_0 = \sup_{\cY} \norm{y}_{2n-1}$, which is finite for fixed $m$.
To make the first of these derivatives small, we use the cutoff
\begin{equation}\label{c-eq:chi}
\chi(s) = \eta \bigl( 1 + m^{-1/4} \log (s / r_0) \bigr) \quad \text{for } s > 0 \andand \chi(0) = 1 .
\end{equation}
Then $\chi = 1$ on $[0, r_0]$, $\chi = 0$ on $[r_0 e^{m^{1/4}}, \infty)$, and $s |\chi'(s)| \leq C m^{-1/4}$.

We can now define the new right-hand side on all of $H^{2n-1}$ by
\begin{equation}\label{c-eq:F}
\cF(y) = \tR(y) - \chi(\norm{y}_{2n-1}) \, D_{p(y)} y .
\end{equation}
The map $\cF$ is bounded in $H$ since $\chi$ has bounded support and $|\bar b_p| \leq L$.

It remains to show that $\cF$ is globally Lipschitz from $H^{2n-1}$ to $H$, as required in~\eqref{c-eq:yeq}.
We prove a more precise estimate, which separates a real multiple of $\p_x^{2n-1}$ from the difference and which is used again in Section~\ref{c-sec:verify}.
We write $\gamma(y) = \chi(\norm{y}_{2n-1}) \, \bar b_{p(y)}$, so that the last term in \eqref{c-eq:F} is $\gamma(y) \p_x^{2n-1} y$.
The scalar $\gamma$ is continuously differentiable on $H^{2n-1}$ since $\chi$ is constant near zero.
For $s = \norm{y}_{2n-1}$ and $p = p(y)$, we have
\begin{equation}\label{c-eq:gamma}
\begin{aligned}
|\gamma'(y) h| \, \norm{\p_x^{2n-1} y} &\leq s |\chi'(s)| \, |\bar b_p| \, \norm{h}_{2n-1} + \chi(s) s \, |\p_p \bar b_p [p'(y) h]| \\
&\leq C m^{-1/4} \norm{h}_{2n-1} + C_m \norm{h} ,
\end{aligned}
\end{equation}
where we used $\norm{p'(y) h}_\sigma \leq \norm{P_m h}_\sigma \leq C_m \norm{h}$.
Next, for $y_1, y_2 \in H^{2n-1}$, we set $h = y_1 - y_2$, $y_\tau = y_2 + \tau h$, and
\[
\kappa(y_1, y_2) = \int_0^1 \gamma(y_\tau) \, d\tau .
\]
Differentiating $\gamma(y_\tau) \p_x^{2n-1} y_\tau$ in $\tau$, we obtain
\[
\cF(y_1) - \cF(y_2) + \kappa(y_1, y_2) \, \p_x^{2n-1} h = \tR(y_1) - \tR(y_2) - \int_0^1 \bigl( \gamma'(y_\tau) h \bigr) \, \p_x^{2n-1} y_\tau \, d\tau .
\]
Thus, by \eqref{c-eq:Rext} and \eqref{c-eq:gamma}, we get
\begin{equation}\label{c-eq:verify}
\norm{\cF(y_1) - \cF(y_2) + \kappa(y_1, y_2) \, \p_x^{2n-1} h} \leq C_m \norm{h} + C m^{-1/4} \norm{h}_{2n-1} .
\end{equation}
The function $\kappa$ is continuous on $H^{2n-1} \times H^{2n-1}$ and satisfies $|\kappa| \leq L$.
Hence, \eqref{c-eq:verify} shows, in particular, that $\cF$ is globally Lipschitz from $H^{2n-1}$ to $H$.

\subsection{Verification of the preparation conditions}\label{c-sec:verify}
We have constructed the global coordinate map $\Psi$ and the prepared nonlinearity $\cF$.
We now verify the preparation conditions of Section~\ref{c-sec:original}, namely the commutation relation \eqref{c-eq:commute}, the implication \eqref{c-eq:lowcoord}, and the condition \eqref{c-eq:cond}, which will allow us to apply Proposition~\ref{c-prop:original}.
Recall that $\Psi$ and $\cF$ depend on the frequency $m$, which has not been fixed yet.
The first two conditions hold for every $m$, the second with a slope $a$ which depends only on the constant $c$ in \eqref{c-eq:Ubounds}.
The third condition then determines~$m$.

\begin{proof}[Proof of \eqref{c-eq:commute}]
For $u \in \cU$, the entire trajectory $u(t) = S_0(t) u$ remains in $\cU$.
Thus, $y(t)$ from \eqref{c-eq:new} belongs to $\cY$ and equals $\Psi^{-1} u(t)$.
Moreover, all the cutoffs in \eqref{c-eq:F} are inactive along this trajectory.
Indeed, since $\norm{y(t)}_{2n-1} \leq r_0$ and $\norm{P_m y(t)}_\sigma = \norm{P_m u(t)}_\sigma < R$, we have, at $y = y(t)$,
\[
\chi(\norm{y}_{2n-1}) = 1, \qquad p(y) = P_m u(t), \andand \tR(y) = R(y) .
\]
Hence, the cutoffs leave \eqref{c-eq:prepared} unchanged, i.e., $y(t)$ solves \eqref{c-eq:yeq} with $\cF$ given by \eqref{c-eq:F}.
By uniqueness for \eqref{c-eq:yeq}, this gives the required agreement \eqref{c-eq:commute}, i.e.,
\[
\Psi^{-1} S_0(t) u = V(t) \Psi^{-1} u . \qedhere
\]
\end{proof}

\begin{proof}[Proof of \eqref{c-eq:lowcoord}]
Let $N \geq m$, $P = P_N$, and $Q = Q_N$.
Let $y_1, y_2 \in H$ and $h = y_1 - y_2$.
By \eqref{c-eq:Psiprop}, we have $P_m h = P_m (\Psi(y_1) - \Psi(y_2))$.
Subtracting \eqref{c-eq:Psi} at $y_1$ and $y_2$, first changing the radial argument and then the parameter, we get
\begin{align*}
\norm{P h} &\leq \norm{P(\Psi(y_1) - \Psi(y_2))} + (1 - c) \norm{h} + C_m \norm{P_m h} \\
&\leq (1 + C_m) \norm{P(\Psi(y_1) - \Psi(y_2))} + (1 - c) \norm{h} ,
\end{align*}
where we used $\norm{p(y_1) - p(y_2)}_\sigma \leq \norm{P_m h}_\sigma \leq C_m \norm{P_m h}$.
Now, if $\norm{Qh} \leq a \norm{Ph}$, then $\norm{h} \leq \sqrt{1 + a^2} \, \norm{Ph}$.
Thus, we fix
\begin{equation}\label{c-eq:slope}
a = c , \qquad \text{so that} \qquad (1 - c) \sqrt{1 + a^2} < 1 ,
\end{equation}
and absorbing the last term proves \eqref{c-eq:lowcoord}.
The key point is that $c$ in \eqref{c-eq:Ubounds}, and thus $a$, is independent of~$m$.
\end{proof}

\begin{proof}[Proof of \eqref{c-eq:cond}]
Let $a$ be as in \eqref{c-eq:slope}.
Since neither $a$ nor the constant $C$ in \eqref{c-eq:verify} depends on $m$, we may choose $m$ such that $C m^{-1/4} \leq a/48$.
This fixes $\Psi$ and $\cF$, and \eqref{c-eq:verify} is \eqref{c-eq:cond} with $K = C_m$ and $\eps = C m^{-1/4}$, where $\kappa$ is the continuous function defined before \eqref{c-eq:verify}.
\end{proof}

\begin{proof}[Proof of Proposition~\ref{c-prop:prepared} and Theorem~\ref{c-thm:main}]
Let $a$ be as in \eqref{c-eq:slope}, and let $m$ be as in the proof of \eqref{c-eq:cond}.
Then $\Psi$ and $\cF$ are fixed, the conditions \eqref{c-eq:commute} and \eqref{c-eq:cond} hold, and \eqref{c-eq:lowcoord} holds for every $N \geq m$.
By \eqref{c-eq:cond}, Lemma~\ref{c-lem:graph} applies for all sufficiently large $N \geq m$.
Hence, by Proposition~\ref{c-prop:original}, the semiflow $S(t) = \Psi V(t) \Psi^{-1}$, which does not depend on $N$, and the sets $\cM_N = \Psi(\cG)$ have all the properties stated in Proposition~\ref{c-prop:prepared}.
Finally, Theorem~\ref{c-thm:main} follows by the argument in Section~\ref{c-sec:return}.
\end{proof}

\part{The Navier--Stokes equations on the sphere}\label{part:sphere}
In this part, we prove Theorem~\ref{s-thm:main}.
We use the notation of Section~\ref{sec:res-sphere} throughout.

\section{From an invariant graph to solutions of Navier--Stokes}\label{s-sec:reduction}

\subsection{The attractor and its absorbing neighborhood}\label{s-sec:attractor}
Let $\cA$ be the global attractor of $S_0(t)$ in $H$.
As in Section~\ref{c-sec:attractor}, we claim that there is a bounded open neighborhood $\cU$ of $\cA$ in $H^1$ with the following properties.
First,
\begin{equation}\label{s-eq:attr}
\cA \text{ is compact in } H^1, \qquad S_0(t)\cA = \cA, \andand S_0(t)\cU \subset \cU
\end{equation}
for all $t \geq 0$.
Second, for every bounded $D \subset H$,
\begin{equation}\label{s-eq:attraction}
\sup_{u \in D} \dist_{H^1}(S_0(t)u, \cA) \longrightarrow 0 \andand S_0(t) D \subset \cU \quad \text{for all sufficiently large } t .
\end{equation}

To prove this claim, we first verify the assertions on $\cA$.
Since the harmonic velocity space on $\bbS^2$ is zero, taking the curl in \cite[Theorems~2.1 and~3.1]{Ily} gives well-posedness and the global attractor in $H$; in particular, $S_0(t)\cA = \cA$.
Moreover, the time-one map $S_0(1)$ is continuous from $H$ to $H^1$.\footnote{\label{s-fn:smoothing}By \cite[Proposition~3.1]{Ily}, solutions from a bounded set in $H$ are uniformly bounded in $H^1$ on $[1/2,1]$.
Here, one applies the proposition to the last half unit of evolution and uses the vorticity energy bound at earlier times.
On such balls, the transport is Lipschitz from $H^1$ to $H$, since $\norm{Bv}_\infty \leq C \norm{v}_1$.
The standard analytic semigroup estimate for a difference $w$, with time measured from the left endpoint, is $\norm{w(t)}_1 \leq C t^{-1/2} \norm{w(0)}$ for $0 < t \leq 1$ within the interval.
Indeed, Duhamel's formula gives $\norm{w(t)}_1 \leq C t^{-1/2} \norm{w(0)} + C \int_0^t (t-s)^{-1/2} \norm{w(s)}_1 \, ds$, and it remains to iterate once and use $\int_0^t [(t-s)s]^{-1/2} \, ds = \pi$ and Gronwall's inequality.
See \cite[Chs.~1 and~3]{Hen} for the semigroup estimates.}
Thus, $\cA = S_0(1)\cA$ is compact in $H^1$.
The attraction in $H^1$ follows by the same argument.
Indeed, since $\cA$ attracts bounded sets in $H$ and is compact in $H$, if $u_j \in D$ and $t_j \to \infty$, then a subsequence satisfies
\[
S_0(t_j - 1) u_j \to z \in \cA \ \text{ in } H \quad \Longrightarrow \quad S_0(t_j) u_j \to S_0(1) z \in \cA \ \text{ in } H^1 ,
\]
which proves the convergence in \eqref{s-eq:attraction}.

It remains to construct $\cU$.
As in \eqref{c-eq:U}, we set
\begin{equation}\label{s-eq:U}
\cU = \Bigl\{ u \in H^1 : \ \sup_{t \geq 0} \dist_{H^1}(S_0(t)u, \cA) < 1 \Bigr\} .
\end{equation}
The remaining properties are verified in the same way as in Section~\ref{c-sec:attractor}, with $H^1$ in place of $H^\sigma$; the absorption of bounded subsets of $H$ follows from the convergence in \eqref{s-eq:attraction}, and the continuous dependence in $H^1$ needed for the openness follows from the local Lipschitz estimate in footnote~\ref{s-fn:smoothing}.
This completes the proof of \eqref{s-eq:attr} and \eqref{s-eq:attraction}.

\subsection{The prepared flow}\label{s-sec:seek}
As in Section~\ref{c-sec:seek}, we call a semiflow $S(t)$ on $H$ a \emph{prepared flow} if it agrees with $S_0(t)$ on~$\cU$.
The following counterpart of Proposition~\ref{c-prop:prepared} is proved in Sections~\ref{s-sec:graph} and~\ref{s-sec:prepare}.

\begin{proposition}[Prepared flow]\label{s-prop:prepared}
There is a prepared flow $S(t)$ on $H$ with the properties stated in Proposition~\ref{c-prop:prepared}, where $H^1$ and $\theta_N = \nu (N+1)^2$ replace $H^\sigma$ and $\beta_N$.
\end{proposition}

\subsection{Returning to the original equation}\label{s-sec:return}
As in Section~\ref{c-sec:return}, we prove Theorem~\ref{s-thm:main} with the graph $\Gamma_N = \cM_N \cap \cU$, where $\cM_N$ is provided by Proposition~\ref{s-prop:prepared} for $N$ sufficiently large.

\begin{proof}[Proof of Theorem~\ref{s-thm:main} assuming Proposition~\ref{s-prop:prepared}]
The proof of Theorem~\ref{c-thm:main} in Section~\ref{c-sec:return} uses only that $\cU$ is a bounded open neighborhood of $\cA$ with the properties \eqref{c-eq:attr} and \eqref{c-eq:attraction}, and the assertions of Proposition~\ref{c-prop:prepared}.
Their counterparts here are \eqref{s-eq:attr}, \eqref{s-eq:attraction}, and Proposition~\ref{s-prop:prepared}.
Therefore, Steps~1--3 of that proof apply with $H^1$ and $\theta_N$ in place of $H^\sigma$ and $\beta_N$, and with $\omega$ and $\omega_*$ in place of $u$ and $u_*$.
Moreover, since \eqref{s-eq:attraction} holds for bounded subsets of $H$, the initial value $\omega(0) \in H$ is arbitrary.
Thus, with $O_N$ defined as in \eqref{c-eq:ON}, we obtain \eqref{s-eq:inv}, the asserted properties of $O_N$ and of $\varphi_N|_{O_N}$, and \eqref{s-eq:track}.
Finally, the regularity of $\varphi_N$ is proved at the end of Section~\ref{s-sec:prepare}.
\end{proof}

\section{Constructing the graph from a condition on the equation}\label{s-sec:graph}

\subsection{The condition on the nonlinearity}\label{s-sec:criterion}
As in Part~\ref{part:circle}, the prepared flow of Proposition~\ref{s-prop:prepared} will be obtained from a semilinear equation for a new variable $y$, which is related to the vorticity by a change of variables $\omega = \Psi(y)$.
In the new variable, the equation reads
\begin{equation}\label{s-eq:yeq}
y_t + \nu A y = \cF(y) ,
\end{equation}
where $\cF \in C_b^2(H^1, H)$.
In the present section, we prove Proposition~\ref{s-prop:prepared} assuming that the equation \eqref{s-eq:ns} has been prepared in the sense of Section~\ref{c-sec:criterion}, with \eqref{s-eq:yeq} and the condition \eqref{s-eq:cond} below in place of \eqref{c-eq:yeq} and \eqref{c-eq:cond}; the construction of $\Psi$ and $\cF$ is carried out in Section~\ref{s-sec:prepare}.

Let $V(t)$ denote the semiflow of \eqref{s-eq:yeq}.
Standard parabolic theory gives a global semiflow on $H$ and
\begin{equation}\label{s-eq:Vsmooth}
\norm{V(1)y - V(1)z}_1 \leq C \norm{y - z}, \qquad \text{where } y, z \in H .
\end{equation}
Indeed, for $H^1$ data, we use \cite[Ch.~3]{Hen} and the estimate in footnote~\ref{s-fn:smoothing}, now with the global Lipschitz constant of $\cF$.
Inserting the bound $C t^{-1/2} \norm{y - z}$ in Duhamel's formula also gives $\sup_{0 \leq t \leq 1} \norm{V(t)y - V(t)z} \leq C \norm{y - z}$.
Both estimates extend by density to $H$.

Fix $N$ and abbreviate $P = P_N$, $Q = Q_N$, $\theta = \theta_N$.
We want the high modes of a difference to be at most $a$ times its low modes, for a prescribed $0 < a < 1/2$.
The spectral gap of $\nu A$ enters through the quadratic form
\[
\cD(h) = ((\nu A - \theta) h, (Q - P) h) = \sum_{j \geq 1} |\nu \lambda_j - \theta| \, \norm{\Pi_j h}^2 .
\]
Here, $\Pi_j$ projects onto degree $j$, and the pairing is a form on $H^1$.
Since $\theta$ is the midpoint of $\nu \lambda_N$ and $\nu \lambda_{N+1}$, the operator $\nu A - \theta$ is negative on $PH$ and positive on $QH$, which gives the second equality and shows that $\cD$ is positive.
The form $\cD$ is the contribution of the linear part of \eqref{s-eq:yeq} when the equation for the difference $h$ of two solutions is tested by $(Q - P) h$; see \eqref{s-eq:sign} below.
We only need the following bound on $\cF'$, which requires that $\cF'$ be small relative to $\cD$.

\begin{lemma}[Graph criterion]\label{s-lem:graph}
Suppose that, for $b = a$ and $b = 1$, we have
\begin{equation}\label{s-eq:cond}
|(\cF'(y) h, (Q - b^2 P) h)| \leq a^2 \cD(h) , \qquad y, h \in H^1 .
\end{equation}
Then there is a bounded map $\Phi \colon PH \to QH$ with $\Lip_H \Phi \leq a$, Lipschitz also into $H^1$, such that
\[
\cG = \graph \Phi \andand V(t) \cG = \cG
\]
for all $t \geq 0$.
Also, for every $y \in H$ there exists $v \in \cG$ with
\begin{equation}\label{s-eq:trackV}
\norm{V(t)y - V(t)v} \leq C_a e^{-\theta t} \dist_H(y, \cG) , \qquad t \geq 0 .
\end{equation}
\end{lemma}

As in Part~\ref{part:circle}, the proof follows the terminal-value argument of~\cite{Kuk}, which is based on the terminal-value problem \eqref{c-eq:tvp}, now for the equation \eqref{s-eq:yeq}.
Again, both the graph and the tracking orbit are obtained by comparing two solutions, and the following lemma, which replaces Lemma~\ref{c-lem:two}, provides the two estimates for their difference $h$ that we need.

\begin{lemma}\label{s-lem:two}
Assume \eqref{s-eq:cond}.
Let $h = y_1 - y_2$ for two solutions of \eqref{s-eq:yeq}, and set
\[
q_b(h) = \norm{Qh}^2 - b^2 \norm{Ph}^2 .
\]
Then, for $0 \leq s \leq t$, we have
\begin{equation}\label{s-eq:cone}
q_b(h(t)) \leq e^{-2\theta (t-s)} q_b(h(s)), \qquad b = a, 1 .
\end{equation}
Moreover, the following two estimates hold.
\begin{enumerate}
\item[(i)] If $Qh(0) = 0$, then
\begin{equation}\label{s-eq:initial}
\norm{Qh(t)} \leq a \norm{Ph(t)} , \qquad t \geq 0 .
\end{equation}
\item[(ii)] If $Ph(T) = 0$, then $\norm{Ph(t)} \leq \norm{Qh(t)}$ for $0 \leq t \leq T$, and
\begin{equation}\label{s-eq:terminalest}
\norm{h(t)} \leq \sqrt{\frac{2}{1-a^2}} \, e^{-\theta t} \norm{Qh(0)}, \qquad 0 \leq t \leq T .
\end{equation}
\end{enumerate}
\end{lemma}

\begin{proof}
Note that the inequality $q_b(h) \leq 0$ is equivalent to $\norm{Qh} \leq b \norm{Ph}$.
Subtracting the equations for $y_1$ and $y_2$ and testing by $(Q - b^2 P) h$, we get
\begin{align*}
\tfrac{1}{2} \frac{d}{dt} q_b(h) + \theta q_b(h) &= (h_t + \theta h, (Q - b^2 P) h) \\
&= - ((\nu A - \theta) h, (Q - b^2 P) h) \\
&\quad + (\cF(y_1) - \cF(y_2), (Q - b^2 P) h) .
\end{align*}
Here, one may first integrate on a compact interval of positive times by $H^{-1}, H^1$ duality and then use continuity in $H$ at zero.
Since $\nu A - \theta$ has opposite signs on the two spaces and $b^2 \leq 1$, we have
\begin{equation}\label{s-eq:sign}
((\nu A - \theta) h, (Q - b^2 P) h) = \cD(Qh) + b^2 \cD(Ph) \geq b^2 \cD(h) .
\end{equation}
Also, integrating \eqref{s-eq:cond} along $y_2 + \tau h$, where $0 \leq \tau \leq 1$, bounds the nonlinear term by $a^2 \cD(h)$, and we have
\[
\cD(h) \geq d \norm{h}^2 , \qquad \text{where } d = \theta - \nu \lambda_N = \nu \lambda_{N+1} - \theta = \nu (N+1) .
\]
Thus, we obtain the two cone inequalities, see~\cite{CFNT, Rob},
\begin{equation}\label{s-eq:conediff}
\tfrac{1}{2} q_a' + \theta q_a \leq 0 \andand \tfrac{1}{2} q_1' + \theta q_1 \leq - (1 - a^2) \cD(h) \leq - \tfrac{3}{4} d \norm{h}^2 ,
\end{equation}
where $q_b = q_b(h(t))$.
Integrating them from $s$ to $t$, we get \eqref{s-eq:cone}.

To prove (i), let $Qh(0) = 0$.
Then $q_a(h(0)) \leq 0$, and \eqref{s-eq:cone} gives $q_a(h(t)) \leq 0$ for $t \geq 0$, which is \eqref{s-eq:initial}.

To prove (ii), suppose that $Ph(T) = 0$.
Then $q_1(h(T)) = \norm{Qh(T)}^2 \geq 0$, so \eqref{s-eq:cone} with $b = 1$ gives
\[
q_1(h(t)) \geq e^{2\theta (T-t)} q_1(h(T)) \geq 0, \qquad 0 \leq t \leq T .
\]
This implies $\norm{Ph(t)} \leq \norm{Qh(t)}$, and hence
\begin{align*}
\tfrac{1-a^2}{2} \norm{h(t)}^2 &\leq (1 - a^2) \norm{Qh(t)}^2 \leq \norm{Qh(t)}^2 - a^2 \norm{Ph(t)}^2 \\
&= q_a(h(t)) \leq e^{-2\theta t} q_a(h(0)) \leq e^{-2\theta t} \norm{Qh(0)}^2 ,
\end{align*}
which is the terminal estimate \eqref{s-eq:terminalest}.
\end{proof}

Next, as in Lemma~\ref{c-lem:finite}, we fix a final time $T$ and solve the terminal-value problem.

\begin{lemma}[The graph at a finite time]\label{s-lem:finite}
Assume \eqref{s-eq:cond}, and let $T \geq 0$.
The map $f_T \colon PH \to PH$ defined by $f_T(x) = P V(T) x$ is a bijection, and
\begin{equation}\label{s-eq:lower}
\norm{f_T(x_1) - f_T(x_2)} \geq e^{-\theta T} \norm{x_1 - x_2} , \qquad x_1, x_2 \in PH .
\end{equation}
Moreover, the map $\Phi_T = Q V(T) f_T^{-1} \colon PH \to QH$ satisfies $V(T) PH = \graph \Phi_T$ and $\Lip \Phi_T \leq a$, and
\begin{equation}\label{s-eq:boundT}
\norm{\Phi_T(p)} \leq \frac{\norm{\cF}_\infty}{\nu \lambda_{N+1}} , \qquad p \in PH .
\end{equation}
\end{lemma}

\begin{proof}
For a prescribed $p \in PH$, we want an initial value $x \in PH$ with $P V(T) x = p$.
For $x_1, x_2 \in PH$, let $h(t) = V(t) x_1 - V(t) x_2$.
Since $Qh(0) = 0$, the inequality \eqref{s-eq:cone} with $b = 1$ reads
\[
\norm{Qh(T)}^2 - \norm{Ph(T)}^2 \leq - e^{-2\theta T} \norm{x_1 - x_2}^2 .
\]
In particular, \eqref{s-eq:lower} holds.
As shown in the proof of Lemma~\ref{c-lem:finite}, where only the finite dimensionality of $PH$ is used, a continuous self-map of $PH$ with such a lower Lipschitz bound is a bijection, and thus $f_T$ is a bijection of $PH$.
Hence, the required initial value is $x = f_T^{-1}(p)$, and by the definition of $\Phi_T$, we have
\[
\Phi_T(p) = Q V(T) f_T^{-1}(p) \andand V(T) PH = \graph \Phi_T .
\]
Next, for $x_i = f_T^{-1}(p_i)$, where $i = 1, 2$, we still have $Q(x_1 - x_2) = 0$, and thus \eqref{s-eq:initial} applies and gives
\begin{align*}
\norm{\Phi_T(p_1) - \Phi_T(p_2)} &= \norm{Q(V(T)x_1 - V(T)x_2)} \\
&\leq a \norm{P(V(T)x_1 - V(T)x_2)} = a \norm{p_1 - p_2} .
\end{align*}
Finally, $Qx = 0$ eliminates the initial term in the high-mode heat formula, so that
\[
\Phi_T(p) = \int_0^T e^{-\nu A (T-s)} Q \cF(V(s)x) \, ds .
\]
Since the lowest eigenvalue of $A$ on $QH$ is $\lambda_{N+1}$, it follows that
\[
\norm{\Phi_T(p)} \leq \norm{\cF}_\infty \int_0^T e^{-\nu \lambda_{N+1} (T-s)} \, ds \leq \frac{\norm{\cF}_\infty}{\nu \lambda_{N+1}} ,
\]
which is \eqref{s-eq:boundT}.
\end{proof}

\begin{proof}[Proof of Lemma~\ref{s-lem:graph}]
We first construct $\Phi$ as the limit of the maps $\Phi_T$ from Lemma~\ref{s-lem:finite} and prove that its graph is strictly invariant.
To this end, we compare the graphs at times $T + s$ and $T$ above the same $p \in PH$.
On the common time interval $[0, T]$, we consider
\[
y_1(t) = V(t+s) f_{T+s}^{-1}(p) \andand y_2(t) = V(t) f_T^{-1}(p) .
\]
At time $T$, the two values are $p + \Phi_{T+s}(p)$ and $p + \Phi_T(p)$, while at time zero, the first point belongs to $\graph \Phi_s$ and the second to $PH$.
In particular, for $h = y_1 - y_2$, we have
\[
Ph(T) = 0 \andand Qh(0) = \Phi_s(P y_1(0)) .
\]
Since $q_a(h(T)) = \norm{Qh(T)}^2$ at the terminal time, \eqref{s-eq:cone} gives
\begin{align*}
\norm{\Phi_{T+s}(p) - \Phi_T(p)}^2 = q_a(h(T)) &\leq e^{-2\theta T} q_a(h(0)) \\
&\leq e^{-2\theta T} \norm{\Phi_s}_\infty^2 .
\end{align*}
Thus, by \eqref{s-eq:boundT}, we have the uniform Cauchy estimate
\begin{equation}\label{s-eq:cauchy}
\sup_{s \geq 0} \norm{\Phi_{T+s} - \Phi_T}_\infty \leq e^{-\theta T} \frac{\norm{\cF}_\infty}{\nu \lambda_{N+1}} .
\end{equation}
Hence, completeness of $QH$ gives a uniform limit on all of $PH$, and we set
\[
\Phi = \lim_{T \to \infty} \Phi_T \andand \cG = \graph \Phi .
\]
Since the uniform bound in \eqref{s-eq:boundT} and the slope bound $\Lip \Phi_T \leq a$ pass to the limit, the map $\Phi$ is bounded and $\Lip_H \Phi \leq a$.

To prove the invariance, we fix $t \geq 0$.
The inclusion $V(t)\cG \subset \cG$ follows from the uniform convergence of the maps $\Phi_T$ and the bound $\Lip \Phi_T \leq a$ in the same way as in the proof of Lemma~\ref{c-lem:graph}.
For the reverse inclusion, we consider the map $x \mapsto P V(t)(x + \Phi(x))$ on $PH$.
For the difference $h$ of two such graph trajectories, we have
\[
q_1(h(0)) \leq - (1 - a^2) \norm{Ph(0)}^2 .
\]
Thus, \eqref{s-eq:cone} yields
\begin{equation}\label{s-eq:graphlower}
\norm{Ph(t)} \geq \sqrt{1 - a^2} \, e^{-\theta t} \norm{Ph(0)} .
\end{equation}
As shown in the proof of Lemma~\ref{c-lem:finite}, a continuous self-map of $PH$ with such a lower Lipschitz bound is a bijection, and thus the low-coordinate map is bijective.
Since its image is all of $PH$, the inclusion $V(t)\cG \subset \cG$ gives $V(t)\cG = \cG$.
Moreover, the restriction of $V(t)$ to $\cG$ is bijective, and thus each graph point lies on a unique complete graph trajectory.

We next prove the tracking estimate \eqref{s-eq:trackV} and the Lipschitz continuity of $\Phi$ into $H^1$, which are the remaining assertions of the lemma.
We fix $y \in H$.
For $T > 0$, the point of $\cG$ over $P V(T) y$ is known explicitly, and its unique preimage on $\cG$ is
\begin{equation}\label{s-eq:vT}
v_T = (V(T)|_{\cG})^{-1} \bigl( P V(T) y + \Phi(P V(T) y) \bigr) .
\end{equation}
Then $h(t) = V(t)y - V(t)v_T$ satisfies $Ph(T) = 0$, and thus Lemma~\ref{s-lem:two}(ii) gives $\norm{P(y - v_T)} \leq {\norm{Q(y - v_T)}}$.
Since $Q v_T = \Phi(P v_T)$, we get
\begin{align*}
\norm{Q(y - v_T)} &\leq \norm{Qy - \Phi(Py)} + a \norm{P(y - v_T)} \\
&\leq \norm{Qy - \Phi(Py)} + a \norm{Q(y - v_T)} .
\end{align*}
Also, since $Qw = \Phi(Pw)$ for every $w \in \cG$, we have
\begin{align*}
\norm{Qy - \Phi(Py)} &\leq \norm{Q(y - w)} + \norm{\Phi(Pw) - \Phi(Py)} \\
&\leq \norm{Q(y - w)} + a \norm{P(y - w)} \\
&\leq \sqrt{1 + a^2} \bigl( \norm{Q(y - w)}^2 + \norm{P(y - w)}^2 \bigr)^{1/2} = \sqrt{1 + a^2} \norm{y - w} .
\end{align*}
Taking the infimum over $w$ and using \eqref{s-eq:terminalest}, we obtain
\[
\norm{V(t)y - V(t)v_T} \leq C_a e^{-\theta t} \dist_H(y, \cG), \qquad 0 \leq t \leq T .
\]
At $t = 0$, this bounds $v_T$ independently of $T$.
Thus, we may choose $T_j \to \infty$ so that $P v_{T_j} \to x$ in the finite-dimensional space $PH$, and then $v_{T_j} \to v = x + \Phi(x)$ in $H$.
Since, for every fixed $t$, the above estimate holds for all sufficiently large $j$, passing to the limit gives \eqref{s-eq:trackV} for the same $v$ at every $t \geq 0$.

It remains to consider the $H^1$ norm on the graph.
Applying \eqref{s-eq:Vsmooth} and \eqref{s-eq:graphlower} on $[-1, 0]$ to the difference $h$ of two complete trajectories in $\cG$, we get
\[
\norm{h(0)}_1 \leq C \norm{h(-1)} \leq C \sqrt{1 + a^2} \norm{Ph(-1)} \leq C_N \norm{Ph(0)} .
\]
Thus, $\Phi$ is Lipschitz into $H^1$, and the proof of Lemma~\ref{s-lem:graph} is complete.
\end{proof}

\subsection{The graph in the original coordinates}\label{s-sec:original}
Lemma~\ref{s-lem:graph} gives an inertial manifold $\cG$ for the equation \eqref{s-eq:yeq} in the variable $y$, and we return to the vorticity as in Section~\ref{c-sec:original}.
Let $\omega = \Psi(y)$, where $\Psi$ is bi-Lipschitz on $H$ and maps $H^1$ into itself Lipschitz continuously on bounded sets, and define
\begin{equation}\label{s-eq:SPsi}
S(t) = \Psi V(t) \Psi^{-1} \andand \cM_N = \Psi(\cG) .
\end{equation}
The same two conditions are needed, namely the commutation relation
\begin{equation}\label{s-eq:commute}
\Psi^{-1} S_0(t) u = V(t) \Psi^{-1} u , \qquad u \in \cU , \quad t \geq 0 ,
\end{equation}
and the implication \eqref{s-eq:lowcoord} below.

\begin{proposition}\label{s-prop:original}
Assume \eqref{s-eq:cond} and \eqref{s-eq:commute}.
Suppose that
\begin{equation}\label{s-eq:lowcoord}
\norm{Q(y_1 - y_2)} \leq a \norm{P(y_1 - y_2)} \quad \Longrightarrow \quad \norm{P(y_1 - y_2)} \leq C_N \norm{P(\Psi(y_1) - \Psi(y_2))}
\end{equation}
for all $y_1, y_2 \in H$.
Then $S(t)$ and $\cM_N$ in \eqref{s-eq:SPsi} have all the properties stated in Proposition~\ref{s-prop:prepared} for this $N$.
\end{proposition}

\begin{proof}
The proof of Proposition~\ref{c-prop:original} applies with $H^1$ and $\theta$ in place of $H^\sigma$ and $\beta_N$.
Here, Lemma~\ref{s-lem:graph} and the estimates \eqref{s-eq:Vsmooth} and \eqref{s-eq:trackV} are used in place of Lemma~\ref{c-lem:graph}, \eqref{c-eq:Vsmooth}, and \eqref{c-eq:trackV}, and the hypotheses \eqref{s-eq:commute} and \eqref{s-eq:lowcoord} in place of \eqref{c-eq:commute} and \eqref{c-eq:lowcoord}.
For later reference, we record the conclusions of Step~1.
Namely, the map $J(x) = P \Psi(x + \Phi(x))$ is a bi-Lipschitz bijection of $PH$ with
\begin{equation}\label{s-eq:Jlower}
\norm{x - x'} \leq C_N \norm{J(x) - J(x')} , \qquad x, x' \in PH ,
\end{equation}
and
\begin{equation}\label{s-eq:phiN}
\cM_N = \graph \varphi_N , \qquad \text{where } \varphi_N = Q \Psi (I + \Phi) J^{-1} .
\end{equation}
Finally, in Step~2, the boundedness of $V(1) \Psi^{-1} D$ in $H^1$ for a bounded ball $D \subset H$ follows from \eqref{s-eq:Vsmooth}.
\end{proof}

As in Part~\ref{part:circle}, Proposition~\ref{s-prop:original} reduces the proof of Proposition~\ref{s-prop:prepared}, and hence of Theorem~\ref{s-thm:main}, to a single construction, which is carried out in Section~\ref{s-sec:prepare}.
Namely, it remains to construct a change of variables $\Psi$ as above and a right-hand side $\cF$ as in \eqref{s-eq:yeq}, and to choose a slope $0 < a < 1/2$, such that the following \emph{preparation conditions} hold for every sufficiently large $N$, with the same pair $(\Psi, \cF)$ for all such~$N$: the commutation relation \eqref{s-eq:commute}, the implication \eqref{s-eq:lowcoord}, and the derivative bound \eqref{s-eq:cond} for $b = a$ and $b = 1$.

\subsection{Further regularity}\label{s-sec:regularity}
The graphs constructed above are in fact continuously differentiable.
The following refinement is independent of the reduction in Section~\ref{s-sec:reduction}.

\begin{corollary}\label{s-cor:reg}
Under the assumptions of Proposition~\ref{s-prop:original}, if $\Psi$ is $C^2$ on $H$ with bounded first and second derivatives, then
\[
\Phi \in C^{1,\alpha}(PH, QH^1) \qquad \text{and} \qquad \varphi_N \in C^{1,\alpha}(PH, QH)
\]
for every $0 < \alpha < 4/(3N+1)$.
\end{corollary}

\begin{proof}
The second inequality of \eqref{s-eq:conediff} leaves room to replace $\theta$ by either $\sigma_\pm = \theta \pm 2d/3$, since $|q_1(h)| \leq \norm{h}^2$.
The condition on $\alpha$ is exactly
\begin{equation}\label{s-eq:alpha}
(1 + \alpha) \sigma_- < \sigma_+ , \qquad \text{since} \qquad \frac{\sigma_+}{\sigma_-} - 1 = \frac{4}{3N+1} .
\end{equation}
For two complete graph trajectories, we have $-q_1(h) \geq (1 - a^2) \norm{h}^2 / (1 + a^2)$ at every time.
Thus, integrating $\tfrac{1}{2} q_1' + \sigma_- q_1 \leq 0$ from $-s$ to $0$ and using \eqref{s-eq:Vsmooth} one unit earlier, we get
\begin{equation}\label{s-eq:backward}
\norm{h(-s)}_1 \leq C \norm{h(-s-1)} \leq C_N e^{\sigma_- s} \norm{Ph(0)} , \qquad s \geq 0 .
\end{equation}

Next, we take complete graph trajectories $y$, $y_+$, and $y_-$ with $Py(0) = x$ and $Py_\pm(0) = x \pm k$, and we set $h_\pm = y_\pm - y$ and $w = h_+ + h_-$.
Then
\[
w_t + \nu A w = \cF'(y) w + \xi \andand Pw(0) = 0 ,
\]
where $\xi = \sum_\pm \bigl( \cF(y + h_\pm) - \cF(y) - \cF'(y) h_\pm \bigr)$.
Since each summand is bounded by $C \min(\norm{h_\pm}_1^2, \norm{h_\pm}_1)$ by the bounded first and second derivatives of $\cF$, the estimate \eqref{s-eq:backward} gives
\[
\norm{\xi(-s)} \leq C \sum_\pm \norm{h_\pm(-s)}_1^{1+\alpha} \leq C_N (e^{\sigma_- s} \norm{k})^{1+\alpha}, \qquad s \geq 0 .
\]
Next, we apply \eqref{s-eq:sign} and \eqref{s-eq:cond} with $b = 1$ to the equation for $w$.
Since $|q_1(w)| \leq \norm{w}^2$, replacing $\theta$ by $\sigma_+$ costs at most $2d \norm{w}^2 / 3$, and thus
\[
\tfrac{1}{2} \frac{d}{dt} q_1(w) + \sigma_+ q_1(w) \leq - \tfrac{d}{12} \norm{w}^2 + \norm{\xi} \norm{w} \leq - \tfrac{d}{24} \norm{w}^2 + \tfrac{6}{d} \norm{\xi}^2 .
\]
Also, the estimate \eqref{s-eq:backward} applied to $h_\pm$ gives $e^{-2\sigma_+ s} q_1(w(-s)) \to 0$ as $s \to \infty$.
Therefore, integrating up to time zero and using $q_1(w(0)) = \norm{w(0)}^2$ since $Pw(0) = 0$, we obtain
\begin{align*}
\norm{w(0)}^2 + \frac{d}{12} \int_0^\infty e^{-2\sigma_+ s} \norm{w(-s)}^2 \, ds
&\leq \frac{12}{d} \int_0^\infty e^{-2\sigma_+ s} \norm{\xi(-s)}^2 \, ds \\
&\leq \frac{C_N \norm{k}^{2+2\alpha}}{\sigma_+ - (1 + \alpha) \sigma_-} .
\end{align*}
Thus, by \eqref{s-eq:alpha}, there is $t_0 \in [-1,-1/2]$ such that $\norm{w(t_0)} \leq C_N \norm{k}^{1+\alpha}$.
Since $\cF'(y)$ is uniformly bounded from $H^1$ to $H$, the same argument as in the proof of \eqref{s-eq:Vsmooth}, applied to the equation for $w$ on $[t_0,0]$, gives
\begin{align*}
\norm{\Phi(x + k) + \Phi(x - k) - 2\Phi(x)}_1 &= \norm{w(0)}_1 \\
&\leq C \left( \norm{w(t_0)} + \sup_{t_0 \leq t \leq 0} \norm{\xi(t)} \right) \\
&\leq C_N \norm{k}^{1+\alpha} .
\end{align*}
The standard second-difference characterization of $C^{1,\alpha}$ now gives the assertion for $\Phi$.
Indeed, it applies to every scalar projection of $\Phi$ with uniform bounds for unit vectors, and taking the supremum in the scalar first-order Taylor estimates gives the same conclusion in $QH^1$.

Finally, the map $J = P \Psi (I + \Phi)$ is $C^{1,\alpha}$ with the uniform lower Lipschitz bound \eqref{s-eq:Jlower}.
Thus, $DJ$ has a uniformly bounded inverse, and $D(J^{-1}) = (DJ \circ J^{-1})^{-1}$ is $\alpha$-H\"older.
Applying \eqref{s-eq:phiN}, we obtain the assertion for $\varphi_N$.
\end{proof}

\section{Preparing the equation on the sphere}\label{s-sec:prepare}

\subsection{Removing the off-diagonal transport}\label{s-sec:conj}
We first identify the term in \eqref{s-eq:ns} which needs to be changed, and then we remove its off-diagonal part by a conjugation.
On $\cU$, we have $\norm{\omega}_1 < R$ for some fixed $R$.
We write $T_v w = Bv \cdot \nabla w$.
Since $F$ may belong only to $H^{-1}$, we first subtract the stationary response to the force, i.e., we set $g = (\nu A)^{-1} F \in H^1$ and $z = \omega - g$, so that
\begin{equation}\label{s-eq:g}
z_t + \nu A z = - T_\omega \omega .
\end{equation}

Next, we split the advecting velocity at a degree $m$, which is to be fixed independently of $N$.
Setting $p = P_m \omega$, we obtain
\begin{equation}\label{s-eq:split}
z_t + (\nu A + T_p) z = - T_p g - T_{Q_m \omega} \omega .
\end{equation}
The last term is small as a bilinear map on $H^1 \times H^1$.
Indeed, the boundedness of $B \colon H^{1/2} \to H^{3/2}$ and the embedding $H^{3/2} \hookrightarrow L^\infty$ give
\begin{equation}\label{s-eq:tail}
\norm{T_{Q_m v} w} \leq \norm{B Q_m v}_\infty \norm{w}_1 \lesssim \norm{Q_m v}_{1/2} \norm{w}_1 \lesssim m^{-1/2} \norm{v}_1 \norm{w}_1 .
\end{equation}
The term $T_p g$ depends only on finitely many coefficients of $\omega$, and thus the remaining difficulty is $T_p z$.

Although $T_p$ is skew-symmetric, it couples the low and high modes in \eqref{s-eq:cond}.
We would like to keep only the part that acts within each degree, i.e., the operator
\begin{equation}\label{s-eq:Dp}
D_p = \sum_{j \geq 1} \Pi_j T_p \Pi_j , \qquad \text{which satisfies} \qquad (D_p h, (Q_N - b^2 P_N) h) = 0 .
\end{equation}
Here, the cancellation holds for every $N$ and $b$ since $Q_N - b^2 P_N$ acts by a scalar on each skew-symmetric block.
Also, we have
\begin{equation}\label{s-eq:Dpbound}
\begin{aligned}
\norm{D_p h}^2 = \sum_{j \geq 1} \norm{\Pi_j T_p \Pi_j h}^2 &\leq \norm{Bp}_\infty^2 \sum_{j \geq 1} \norm{\nabla \Pi_j h}^2 \\
&\lesssim \norm{p}_1^2 \norm{h}_1^2 .
\end{aligned}
\end{equation}

We remove the off-diagonal part $T_p - D_p$ of the transport by a conjugation, up to a bounded operator.
Namely, we use the variable $y = U_p z$, where the operator $U_p$ must fix the first $m$ degrees so that we can recover $p$ from $y$.
Moreover, its inverse is chosen positive and bounded above by the identity so that the graph can still be parametrized by the original low modes.

\begin{lemma}\label{s-lem:conj}
For $p \in P_m H$ with $\norm{p}_1 \leq 2R$, there is a real invertible operator $U_p$ leaving the first $m$ degrees fixed, with
\begin{equation}\label{s-eq:conj}
U_p P_m = P_m U_p = P_m \andand U_p (\nu A + T_p) U_p^{-1} = \nu A + D_p + E_p
\end{equation}
on $H^2$, where $E_p$ is bounded on $H$.
For fixed $m$, $U_p^{\pm 1}$ are smooth in $p$ on $H^s$ for $s = 0, 1, 2$, and $E_p$ is smooth in $p$ on $H$.
Moreover, we have the uniform bounds
\begin{equation}\label{s-eq:Ubounds}
0 < c I \leq U_p^{-1} \leq I \quad \text{on } H ,
\end{equation}
and, for $s = 0, 1$,
\begin{equation}\label{s-eq:Unorms}
\norm{U_p^{\pm 1}}_{s \to s} \leq C_{R,\nu} \andand \norm{\p_p U_p^{\pm 1}[q]}_{s \to s} \leq C_{R,\nu} \norm{q}_1 , \qquad q \in P_m H .
\end{equation}
Here, the constant $c > 0$ depends only on $R$ and $\nu$, while the bounds for $E_p$ may depend on $m$.
\end{lemma}

\begin{proof}
\emph{Step~1.}
First, we average out the off-diagonal blocks of $T_p$.
That is, we construct an operator $J$ whose commutator with a first-order operator $L$ equals $T_p - D_p$.
Let $L = (A + 1/4)^{1/2}$, so that $L \Pi_j = (j + 1/2) \Pi_j$.
On the complexification, we use the notation
\[
T(t) = e^{itL} T_p e^{-itL} \andand \langle Z \rangle = \frac{1}{2\pi} \int_0^{2\pi} Z(t) \, dt .
\]
The reason for using $L$ is the exact identity
\[
\Pi_j T(t) \Pi_k = e^{it(j-k)} \Pi_j T_p \Pi_k .
\]
Thus, $T(t)$ is periodic, and $\langle T \rangle = D_p$.
As in the averaging argument of \cite[Lemma~3.5]{BGMR}, we set
\begin{equation}\label{s-eq:avg}
W = T_p - D_p \andand J = i \langle (t - \pi) T(t) \rangle .
\end{equation}
Integrating the scalar exponential in each block, we obtain
\begin{equation}\label{s-eq:J}
\Pi_j J \Pi_k =
\begin{cases}
(j-k)^{-1} \Pi_j T_p \Pi_k, & j \neq k, \\
0, & j = k
\end{cases}
\andand [L, J] = W .
\end{equation}
Each block maps real harmonics to real harmonics, and the skew-symmetry of $T_p$ and the change of sign of $j - k$ show that $J$ is symmetric.

\smallskip
\noindent\emph{Step~2.}
Next, we pass from $L$ to $\nu A$.
Namely, we modify $J$ to an operator $G$ of order zero whose commutator with $\nu A$ agrees with $W$ up to a bounded operator.
We use the standard scalar pseudodifferential calculus on the closed sphere.
First, Egorov's theorem gives a smooth family $T(t)$ of order one on the compact time interval, and thus $D_p$, $J$, and $W$ have order at most one (see also \cite[Appendix~B]{BGMR}).
Here, one may include the constants when applying the calculus, since $T_p$ annihilates constants and has mean-zero range.
Recall that the commutator of scalar operators of orders $s$ and $t$ has order at most $s + t - 1$.

Since $A = L^2 - 1/4$, we define the symmetric order-zero operator
\[
G = \frac{1}{2\nu} L^{-1/2} J L^{-1/2} .
\]
Then, using $[L^2, J] = LW + WL$, we get
\begin{equation}\label{s-eq:comm}
\begin{aligned}
{} [\nu A, G] &= \tfrac{1}{2} \bigl( L^{1/2} W L^{-1/2} + L^{-1/2} W L^{1/2} \bigr) \\
&= W + \tfrac{1}{2} [[L^{1/2}, W], L^{-1/2}] .
\end{aligned}
\end{equation}
Since the inner commutator has order at most $1/2$, the double commutator has order at most $-1$.
In particular, $[\nu A, G]$ agrees with the unwanted part $W$ up to a bounded operator.

\smallskip
\noindent\emph{Step~3.}
Next, we define $U_p$ and prove the uniform bounds \eqref{s-eq:Ubounds} and \eqref{s-eq:Unorms}.
To keep the constants independent of $m$, we estimate $G$ directly from the average in \eqref{s-eq:avg}.
Since the group $e^{itL}$ is an isometry on every $H^s$, we have, for $s = 0, 1$,
\begin{align*}
\norm{G}_{s \to s} &\lesssim_\nu \norm{L^{-1/2} T_p L^{-1/2}}_{s \to s} \\
&\lesssim_\nu \norm{Bp}_{H^2} \lesssim_\nu \norm{p}_1 .
\end{align*}
Indeed, $\nabla L^{-1/2} \colon H^s \to H^{s-1/2}$, and multiplication by an $H^2$ function is bounded on $H^{-1/2}$ and $H^{1/2}$ on a surface.
The same bound for $\p_p G[q]$ follows from linearity.

Now, we choose $\beta = \beta(R, \nu) > 0$ such that $\norm{G}_{0 \to 0} \leq \beta$ on the parameter ball and set
\[
K_p = Q_m (G + \beta I) Q_m \andand U_p = e^{K_p} .
\]
Then the projections ensure $U_p P_m = P_m U_p = P_m$, while the shift ensures $0 \leq K_p \leq 2\beta I$ on $H$, so that $c = e^{-2\beta}$ works in \eqref{s-eq:Ubounds}.
The remaining estimates follow by differentiating the operator exponential, using
\[
\p_p e^{K_p}[q] = \int_0^1 e^{(1-t) K_p} \, \p_p K_p[q] \, e^{t K_p} \, dt .
\]

\smallskip
\noindent\emph{Step~4.}
Finally, we verify the conjugation identity in \eqref{s-eq:conj}, where the remainder $E_p$ is computed explicitly and is shown to be bounded on $H$.
For fixed $m$, the difference $K_p - G - \beta I$ has a smooth kernel, since each term contains a projection onto finitely many smooth modes.
Thus, \eqref{s-eq:comm} shows that $W - [\nu A, K_p]$ has order at most $-1$.
Next, for $C = \nu A$ or $C = T_p$, differentiating $e^{t K_p} C e^{-t K_p}$ on $H^2$ gives $e^{t K_p} [K_p, C] e^{-t K_p}$.
Integrating twice for $\nu A$ and once for $T_p$, we obtain \eqref{s-eq:conj} with
\begin{align*}
E_p &= W - [\nu A, K_p] \\
&\quad + \int_0^1 e^{t K_p} \bigl[ K_p, T_p + (1-t) [K_p, \nu A] \bigr] e^{-t K_p} \, dt .
\end{align*}
Since the operator $T_p + (1-t)[K_p, \nu A]$ has order at most one, the commutator in the integral has order at most zero and is thus bounded on $H$.
Moreover, all the operators before exponentiation depend polynomially on $p$ in their indicated orders, and the exponential series converges in operator norm on each of $H$, $H^1$, and $H^2$, with all parameter derivatives on the fixed compact parameter ball.
This proves the lemma.
\end{proof}

\subsection{The equation in the new coordinates}\label{s-sec:newcoord}
For $\omega \in \cU$, we set
\begin{equation}\label{s-eq:new}
y = U_p (\omega - g) , \qquad \text{where } p = P_m \omega .
\end{equation}
Since $P_m U_p = P_m$, the inverse on this set is given by
\begin{equation}\label{s-eq:inverse}
P_m (y + g) = p, \qquad z = U_p^{-1} y, \andand \omega = g + U_p^{-1} y .
\end{equation}
For $s = 0, 1$, the bounds \eqref{s-eq:Unorms} applied to these two formulas give
\begin{equation}\label{s-eq:equiv}
C_m^{-1} \norm{\omega - \omega'}_s \leq \norm{y - y'}_s \leq C_m \norm{\omega - \omega'}_s .
\end{equation}
Indeed, $p - p' = P_m(\omega - \omega') = P_m(y - y')$, and the norms on $P_m H$ are equivalent.

Along a trajectory in $\cU$, the right side of \eqref{s-eq:g} is bounded in $H$.
Thus, testing with $Az$ by spectral truncation gives $z \in L^2_{\mathrm{loc}}(H^2)$ and $z_t \in L^2_{\mathrm{loc}}(H)$, and we have, almost everywhere,
\[
\dot p = - P_m (\nu A z + T_\omega \omega) =: \ell(\omega) \andand y_t = U_p z_t + \p_p U_p[\ell(\omega)] z .
\]
Combining \eqref{s-eq:split} and \eqref{s-eq:conj}, we arrive at
\begin{equation}\label{s-eq:prepared}
y_t + \nu A y + D_p y = R_0(y) + R_1(y) ,
\end{equation}
where
\begin{equation}\label{s-eq:R0R1}
R_0(y) = \p_p U_p[\ell(\omega)] z - E_p y - U_p T_p g \andand R_1(y) = - U_p T_{Q_m \omega} \omega .
\end{equation}
We will extend $R_0$ using the $H$ norm and $R_1$ using the $H^1$ norm.
This distinction keeps the derivative of $R_0$ of order zero and the derivative of $R_1$ small.

\subsection{Construction of the global coordinate map}\label{s-sec:Psi}
The formulas \eqref{s-eq:inverse} recover $\omega$ from $y$ only on the image of $\cU$.
We now extend them to a map $\Psi$ defined on all of $H$.
As in Section~\ref{c-sec:Psi}, we use the function $\eta$ and the cutoffs $\rho_r^Z$ defined in \eqref{c-eq:rho} for a Hilbert space~$Z$.
Recall that
\begin{equation}\label{s-eq:rho}
\rho_r^Z(x) = x \ \text{ if } \norm{x}_Z \leq r, \qquad \norm{\rho_r^Z(x)}_Z \leq 2r, \andand \Lip_Z \rho_r^Z \leq 1 .
\end{equation}
In addition, the map $\rho_r^Z$ is the identity near zero and has bounded derivatives of every positive order.

By \eqref{s-eq:Unorms}, we may choose $r > 1$ independently of $m$ so that $\norm{U_p(\omega - g)}_1 < r$ on $\cU$.
For arbitrary $y \in H$, we use the parameter
\begin{equation}\label{s-eq:param}
p(y) = \rho_R^{H^1}(P_m(y + g))
\end{equation}
and define the extension
\begin{equation}\label{s-eq:Psi}
\Psi(y) = g + y + (U_{p(y)}^{-1} - I) \rho_r^H(y) .
\end{equation}
The two cutoffs in \eqref{s-eq:Psi} are inactive on the image of $\cU$ under \eqref{s-eq:new}; in particular, $\Psi(y) = \omega$ there.
Moreover,
\begin{equation}\label{s-eq:Psiprop}
P_m \Psi(y) = P_m(y + g) \andand \norm{U_{p(y)}^{-1} - I}_{H \to H} \leq 1 - c .
\end{equation}

\smallskip
\noindent\emph{Inverting $\Psi$.}
Given $\omega \in H$, the first identity forces $p(y) = \rho_R^{H^1}(P_m \omega)$.
With this value of $p$ fixed, we solve
\[
y = \omega - g - (U_p^{-1} - I) \rho_r^H(y) .
\]
The right side is a contraction with constant $1 - c$ by \eqref{s-eq:rho} and \eqref{s-eq:Psiprop}, and it is uniformly Lipschitz in $\omega$ since $P_m$ has finite rank and $\rho_r^H$ is bounded.
Hence, the inverse is globally Lipschitz.
Moreover, the formula \eqref{s-eq:Psi} and Lemma~\ref{s-lem:conj} give bounded first and second derivatives of $\Psi$ on $H$.
Also, on bounded subsets of $H^1$, the map $\rho_r^H$ is Lipschitz in $H^1$ by its radial formula \eqref{c-eq:rho}, and thus the same holds for $\Psi$.
Thus, $\Psi$ is bi-Lipschitz on $H$ and maps $H^1$ into itself Lipschitz continuously on bounded sets, as required in Section~\ref{s-sec:original}.

\subsection{Construction of the prepared nonlinearity}\label{s-sec:F}
Next, we extend the right-hand side of \eqref{s-eq:prepared} to all of $H^1$.
To this end, we use \eqref{s-eq:R0R1} to define $R_0$ and $R_1$ with the substitutions
\[
p = p(y), \qquad z = U_p^{-1} y, \andand \omega = g + z .
\]
These are the arguments in the formulas for the remainders, and they agree with \eqref{s-eq:inverse} on the image of $\cU$.
Also, in $\ell(\omega)$, we use $A P_m z$ for $P_m A z$.

\smallskip
\noindent\emph{The term $R_0$.}
For $\zeta \in P_m H$ with $\norm{\zeta} = 1$, integration by parts gives
\[
|(T_v w, \zeta)| = |(w, Bv \cdot \nabla \zeta)| \leq \norm{w} \norm{Bv}_{L^2} \norm{\nabla \zeta}_\infty \leq C_m \norm{v} \norm{w} .
\]
Hence, $P_m T_v w$ extends to a bounded bilinear map on $H \times H$, and thus $\ell(\omega)$ is smooth on $H$ with derivatives bounded on bounded sets.
In addition, $p(y)$ is a smooth function of finitely many linear coordinates of $y$, and $p \mapsto T_p g$ is a bounded linear map from $P_m H$ to $H$ for fixed $m$.
Therefore, Lemma~\ref{s-lem:conj} gives
\begin{equation}\label{s-eq:R0}
\sup_{\norm{y} \leq 2r} \bigl( \norm{R_0(y)} + \norm{R_0'(y)}_{H \to H} + \norm{R_0''(y)}_{H \times H \to H} \bigr) \leq C_m .
\end{equation}

\smallskip
\noindent\emph{The term $R_1$.}
For $\norm{y}_1 \leq 2r$, we use $\norm{p'(y) h}_1 \leq \norm{P_m h}_1$ and \eqref{s-eq:Unorms} to get
\[
\norm{\omega}_1 \leq C \andand \norm{\omega'(y) h}_1 = \norm{U_p^{-1} h + \p_p (U_p^{-1})[p'(y) h] y}_1 \leq C \norm{h}_1 ,
\]
where the constants are independent of $m$.
Writing $w = \omega'(y) h$ for this directional derivative, we have
\begin{align*}
R_1'(y) h = {} & - \p_p U_p[p'(y) h] T_{Q_m \omega} \omega \\
& - U_p \bigl( T_{Q_m w} \omega + T_{Q_m \omega} w \bigr) .
\end{align*}
Applying \eqref{s-eq:tail} to each transport term, we obtain
\begin{equation}\label{s-eq:R1}
\sup_{\norm{y}_1 \leq 2r} \bigl( \norm{R_1(y)} + \norm{R_1'(y)}_{H^1 \to H} \bigr) \leq C m^{-1/2} .
\end{equation}
A second differentiation gives a bounded bilinear map $H^1 \times H^1 \to H$ on this ball; for this bound, $m$ may be fixed.

\smallskip
\noindent\emph{The term $D_p y$.}
By \eqref{s-eq:Dp}, the derivative $D_p h$ contributes zero to the graph criterion \eqref{s-eq:cond}; however, a derivative falling on a cutoff need not cancel.
To make that derivative small, we use the cutoff
\begin{equation}\label{s-eq:chi}
\chi(s) = \eta \bigl( 1 + m^{-1/2} \log(s/r) \bigr) \quad \text{for } s > 0 \andand \chi(0) = 1 .
\end{equation}
Then $\chi = 1$ on $[0, r]$, $\chi = 0$ on $[r e^{\sqrt{m}}, \infty)$, and $s |\chi'(s)| \leq C m^{-1/2}$.

We can now define the new right-hand side on all of $H^1$ by
\begin{equation}\label{s-eq:F}
\cF(y) = R_0(\rho_r^H(y)) + R_1(\rho_r^{H^1}(y)) - \chi(\norm{y}_1) D_{p(y)} y .
\end{equation}
The bounds above give $\cF \in C_b^2(H^1, H)$.
Indeed, the cutoffs $\rho_r^H$ and $\rho_r^{H^1}$ have bounded derivatives and, by \eqref{s-eq:rho}, map into the balls on which \eqref{s-eq:R0}, \eqref{s-eq:R1}, and the bound for $R_1''$ hold.
Hence, the first two terms are bounded together with their first two derivatives, and the same is true of the last term by \eqref{s-eq:Dpbound}, since $\chi$ has bounded support and is constant near zero.

\subsection{Verification of the preparation conditions}\label{s-sec:verify}
We have constructed the global coordinate map $\Psi$ and the prepared nonlinearity $\cF$.
We now verify the preparation conditions of Section~\ref{s-sec:original}, namely the commutation relation \eqref{s-eq:commute}, the implication \eqref{s-eq:lowcoord}, and the derivative bound \eqref{s-eq:cond}, which will allow us to apply Proposition~\ref{s-prop:original}.
Recall that $\Psi$ and $\cF$ depend on the degree $m$, which has not been fixed yet.
The first two conditions hold for every $m$, the second with a slope $a$ which depends only on the constant $c$ in \eqref{s-eq:Ubounds}.
The third condition then determines $m$, and it holds for all sufficiently large $N$.

\begin{proof}[Proof of \eqref{s-eq:commute}]
For $u \in \cU$, the entire trajectory $\omega(t) = S_0(t)u$ remains in $\cU$.
Thus, $y(t)$ from \eqref{s-eq:new} equals $\Psi^{-1} \omega(t)$.
Moreover, all the cutoffs are inactive along this trajectory.
Indeed, since $\norm{y(t)}_1 < r$ and $\norm{P_m(y(t) + g)}_1 = \norm{P_m \omega(t)}_1 < R$, we have, at $y = y(t)$,
\[
\rho_r^H(y) = \rho_r^{H^1}(y) = y, \qquad \chi(\norm{y}_1) = 1, \andand p(y) = P_m \omega(t) .
\]
Hence, the cutoffs leave \eqref{s-eq:prepared} unchanged, i.e., $y(t)$ solves \eqref{s-eq:yeq} with $\cF$ given by \eqref{s-eq:F}.
By uniqueness for \eqref{s-eq:yeq}, this gives the required agreement \eqref{s-eq:commute}, i.e.,
\[
\Psi^{-1} S_0(t) u = V(t) \Psi^{-1} u . \qedhere
\]
\end{proof}

\begin{proof}[Proof of \eqref{s-eq:lowcoord}]
Let $N \geq m$, $P = P_N$, and $Q = Q_N$.
Let $y_1, y_2 \in H$ and $h = y_1 - y_2$.
By \eqref{s-eq:Psiprop}, we have $P_m h = P_m(\Psi(y_1) - \Psi(y_2))$.
Subtracting \eqref{s-eq:Psi} at $y_1$ and $y_2$, first changing the radial argument and then the parameter, we get
\begin{align*}
\norm{Ph} &\leq \norm{P(\Psi(y_1) - \Psi(y_2))} + (1 - c) \norm{h} + C_m \norm{P_m h} \\
&\leq (1 + C_m) \norm{P(\Psi(y_1) - \Psi(y_2))} + (1 - c) \norm{h} ,
\end{align*}
where we used $\norm{p(y_1) - p(y_2)}_1 \leq \norm{P_m h}_1 \leq C_m \norm{P_m h}$.
Now, if $\norm{Qh} \leq a \norm{Ph}$, then $\norm{h} \leq \sqrt{1 + a^2} \norm{Ph}$.
Thus, we fix
\begin{equation}\label{s-eq:slope}
a = c/4 , \qquad \text{so that} \qquad (1 - c) \sqrt{1 + a^2} < 1 ,
\end{equation}
and absorbing the last term proves \eqref{s-eq:lowcoord}.
The key point is that $c$ in \eqref{s-eq:Ubounds}, and thus $a$, is independent of $m$.
\end{proof}

\begin{proof}[Proof of \eqref{s-eq:cond}]
Let $a$ be as in \eqref{s-eq:slope}.
We claim that, for $s = \norm{y}_1$ and $p = p(y)$, we have
\begin{equation}\label{s-eq:Fprime}
\norm{\cF'(y) h + \chi(s) D_p h} \leq C_m \norm{h} + C m^{-1/2} \norm{h}_1 .
\end{equation}
Here and below, $C$ is independent of $m$ and $N$, and $C_m$ is independent of $N$.
Indeed, the first two terms of \eqref{s-eq:F} give the two bounds in \eqref{s-eq:Fprime} directly by \eqref{s-eq:rho}, \eqref{s-eq:R0} and \eqref{s-eq:R1}, while the remaining derivatives satisfy
\[
\chi(s) \norm{D_{p'(y) h} y} \leq C \chi(s) s \norm{P_m h}_1 \leq C_m \norm{h} ,
\]
and
\[
|\chi'(s)| \norm{h}_1 \, \norm{D_p y} \leq C s |\chi'(s)| \norm{h}_1 \leq C m^{-1/2} \norm{h}_1
\]
by \eqref{s-eq:Dpbound} and \eqref{s-eq:chi}.
This proves \eqref{s-eq:Fprime}.

For $P = P_N$, $Q = Q_N$, and $\theta = \nu (N+1)^2$, recall that $\cD(h) = \sum_{j \geq 1} |\nu \lambda_j - \theta| \, \norm{\Pi_j h}^2$.
Hence,
\[
\nu (N+1) \norm{h}^2 \leq \cD(h) \andand \nu \norm{h}_1^2 \leq (\nu + \theta) \norm{h}^2 + \cD(h) \leq (N + 3) \cD(h) ,
\]
and multiplying the two inequalities gives $\nu \norm{h} \norm{h}_1 \leq 2 \cD(h)$.
Since, for $b = a, 1$, the diagonal term cancels by \eqref{s-eq:Dp}, we obtain
\begin{equation}\label{s-eq:final}
\begin{aligned}
|(\cF'(y) h, (Q - b^2 P) h)| &= |(\cF'(y) h + \chi(s) D_p h, (Q - b^2 P) h)| \\
&\leq C_m \norm{h}^2 + C m^{-1/2} \norm{h} \norm{h}_1 \\
&\leq \left( \frac{C_m}{\nu (N+1)} + \frac{2C}{\nu \sqrt{m}} \right) \cD(h) .
\end{aligned}
\end{equation}
We first choose $m$ such that $2C / \nu \sqrt{m} \leq a^2 / 2$, which fixes $\Psi$ and $\cF$.
Then $C_m / \nu (N+1) \leq a^2 / 2$ for all sufficiently large $N \geq m$, and \eqref{s-eq:cond} follows.
\end{proof}

\begin{proof}[Proof of Proposition~\ref{s-prop:prepared} and Theorem~\ref{s-thm:main}]
Let $a$ be as in \eqref{s-eq:slope}, and let $m$ be as in the proof of \eqref{s-eq:cond}.
Then $\Psi$ and $\cF$ are fixed, and the conditions \eqref{s-eq:cond}, \eqref{s-eq:commute}, and \eqref{s-eq:lowcoord} hold for every sufficiently large $N$.
Hence, by Proposition~\ref{s-prop:original}, the semiflow $S(t) = \Psi V(t) \Psi^{-1}$, which does not depend on $N$, and the sets $\cM_N = \Psi(\cG)$ have all the properties stated in Proposition~\ref{s-prop:prepared}.
The assertions of Theorem~\ref{s-thm:main} other than the regularity of $\varphi_N$ then follow by the argument in Section~\ref{s-sec:return}.
Finally, by Lemma~\ref{s-lem:conj} and \eqref{s-eq:param}--\eqref{s-eq:Psi}, the map $\Psi$ is also $C^2$ from $H^1$ into itself, with first and second derivatives bounded on bounded sets.
Since $O_N$ is bounded, applying \eqref{s-eq:phiN} with the estimates for $\Phi$ and $J^{-1}$ in the proof of Corollary~\ref{s-cor:reg} gives $\varphi_N|_{O_N} \in C^{1,\alpha}(O_N, Q_N H^1)$ for $0 < \alpha < 4/(3N+1)$.
Taking $\alpha = 1/N$ for $N \geq 2$, we obtain the last assertion of Theorem~\ref{s-thm:main}.
\end{proof}

\section*{Conflicts of interest}

 All authors declare that they do not have conflicts of interest.

\section*{Data availability statement}
Data sharing is not applicable to this article as no datasets were generated or analyzed during the current study.

\section*{Acknowledgments}
The authors were supported in part by the Simons grant SFI-MPS-TSM-00025796.

\section*{Disclosure on AI use}
The authors used ChatGPT to help develop parts of the mathematical arguments and Claude to assist with writing and exposition.

The use of ChatGPT was guided by the authors’ proposed middle-third argument and earlier work~\cite{K03,K05} on Dirichlet quotient bounds on the attractor.

\end{document}